\documentclass[preprint,3p,12pt]{elsarticle}
\usepackage[utf8]{inputenc}
\usepackage{amsmath,amsthm,mathtools}
\usepackage{newtxtext,newtxmath}
\usepackage{microtype}
\usepackage{enumitem}
\usepackage{needspace}
\usepackage{etoolbox}
\usepackage[ruled,vlined,linesnumbered]{algorithm2e}
\usepackage{todonotes}
\usepackage{tikz}
\usetikzlibrary{arrows.meta,positioning,calc}

\usepackage[most]{tcolorbox}
\newtcolorbox{algproc}[1]{
  enhanced jigsaw,
  breakable,
  colback=white,
  colframe=black,
  colbacktitle=black!10,
  coltitle=black,
  fonttitle=\normalfont\small,
  title={#1},
  title after break={},
  boxrule=1.5pt,
  arc=2pt,
  left=7pt,
  right=7pt,
  top=6pt,
  bottom=6pt,
  before skip=7pt,
  after skip=7pt,
  pad at break*=1mm,
  overlay first={
    \draw[black,line width=1pt]
      (frame.south west)--(frame.south east);
  },
  overlay middle={
    \draw[black,line width=1pt]
      (frame.north west)--(frame.north east);
    \draw[black,line width=1pt]
      (frame.south west)--(frame.south east);
  },
  overlay last={
    \draw[black,line width=1pt]
      (frame.north west)--(frame.north east);
  }
}
\usepackage{enumitem}

\newenvironment{procsteps}{
  \begin{description}[
    leftmargin=1.6cm,
    labelwidth=1.3cm,
    labelsep=0.3cm,
    font=\bfseries,
    itemsep=5pt,
    parsep=0pt,
    topsep=5pt
  ]
}{
  \end{description}
}

\newcommand{\ProcStep}[1]{\item[Step #1.]}

\usepackage[hidelinks]{hyperref}
\hypersetup{pdftitle={Structured determinants and Smith equivalence of multivariate polynomial matrices},pdfauthor={}}
\setlist[enumerate]{itemsep=3pt,topsep=5pt}
\newtheorem{theorem}{Theorem}[section]
\newtheorem{lemma}[theorem]{Lemma}
\newtheorem{proposition}[theorem]{Proposition}
\newtheorem{corollary}[theorem]{Corollary}
\theoremstyle{definition}
\newtheorem{definition}[theorem]{Definition}
\newtheorem{example}[theorem]{Example}
\newtheorem{remark}[theorem]{Remark}
\newtheorem{problem}[theorem]{Problem}
\newcommand{\GL}{\operatorname{GL}}
\newcommand{\SL}{\operatorname{SL}}
\newcommand{\diag}{\operatorname{diag}}
\newcommand{\rank}{\operatorname{rank}}
\newcommand{\Frac}{\operatorname{Frac}}

\begin{document}
\begin{frontmatter}
\title{Structured determinants and Smith equivalence of multivariate polynomial matrices\tnoteref{fund}}
\tnotetext[fund]{This work was supported by the National Natural Science Foundation of China (Grant Nos. 12271154, 12371507 and 12401662).}
\author[1]{Zuo Chen} %% Author name
\ead{chenzuo98@163.com}
\author[jku]{Yiman Gao}
\ead{ymgao@risc.jku.at}
\author[1]{Dongmei Li\corref{cor1}}
\ead{dmli@hnust.edu.cn}

%\affiliation[1]{organization={School of Mathematics and Statistics},%Department and Organization
%            addressline={Hunan University of Science and Technology},
%            city={Xiangtan},
%            postcode={411201},
%            %state={},
%            country={China}}
\address[1]{School of Mathematics and Statistics, Hunan University of Science and Technology, \\ Xiangtan, 411201, China}

\address[jku]{Johannes Kepler University Linz, Research Institute for Symbolic Computation (RISC), \\ Altenberger Stra\ss e 69, 4040 Linz, Austria}

\cortext[cor1]{Corresponding author}

\begin{abstract}
In this paper, we study the equivalence problem for multivariate polynomial matrices and their Smith forms. 
We present a criterion for Smith form equivalence for a class of multivariate polynomial matrices, allowing arbitrary powers of a possibly nonmonic linear factor in their determinantal structure. 
 Such a matrix is equivalent to its Smith form if and only if its reduced minors of each order up to its rank generate the unit ideal, thereby going beyond previous criteria for univariate determinantal divisors and powers of monic linear factors.
Our proof combines successive factor extraction over a localized polynomial ring with elementary matrix lifting in the bivariate case, and employs a local--global principle to extend the result to the multivariate setting. Based on these constructive proofs, we develop an algorithm that decides Smith form equivalence and explicitly computes the corresponding unimodular transformation matrices. We illustrate the algorithm with a trivariate example. Furthermore,  we extend the criterion to linear factors with multivariate constant terms satisfying a suitable comaximality condition.
\end{abstract}
\end{frontmatter}

\section{Introduction}\label{sec:introduction}

Polynomial matrices %are important objects
play an important role
 in linear algebra, commutative algebra and symbolic computation, with applications in %areas such as 
multidimensional systems, control theory and signal processing \cite{2,1,4,3}. Among various canonical forms of polynomial matrices, the Smith form is particularly useful, as its diagonal structure directly reveals the invariant factors and facilitates the analysis of associated modules and polynomial systems. This motivates the study of equivalence of polynomial matrices to Smith  forms.
  %The Smith form of a matrix has a simple diagonal structure and useful algebraic properties. The study of equivalence between a polynomial matrix and its Smith form connects algebraic theory with practical engineering problems.
%Over the univariate polynomial ring $K[x]$, where $K$ is a field, every polynomial matrix is equivalent to its Smith form by elementary transformations. 
Since the univariate polynomial ring $K[x]$ over a field $K$ is a Euclidean domain, each polynomial matrix over $K[x]$ is equivalent to its Smith form.  
Storjohann and Labahn~\cite{SL1997} developed efficient algorithms for computing Smith forms of univariate polynomial matrices.
In contrast, a polynomial ring over a field $K$ in two or more variables is not a principal ideal domain, and a multivariate polynomial matrix is not necessarily equivalent to its Smith form.

From a module-theoretic perspective, the equivalence problem is closely related to the isomorphism problem of finitely presented modules,  which is a challenging problem in algebra. On the computational side,
matrix reduction methods based on module theory have also
been studied. Boudellioua~\cite{Boudellioua2012} used
constructive Quillen--Suslin methods to develop algorithms
that reduce certain classes of multivariate polynomial
matrices to Smith form. Related work on Serre
reduction and matrix factorization can be found
in~\cite{BoudelliouaQuadrat2010,CluzeauQuadrat2015}.
Despite these advances, the equivalence problem remains extremely difficult, even for $2\times 2$ binary polynomial matrices.
%which is highly difficult in algebra, 
%apart from the case of principal ideal domains. Even for $2\times2$ bivariate polynomial matrices, the equivalence problem presents nontrivial difficulties. 
In 1978, Frost and Storey~\cite{FrostStorey1978} proposed that a bivariate polynomial matrix is equivalent to its Smith form if and only if the reduced minors of each order generate the unit ideal. However, they subsequently constructed a counterexample~\cite{FrostStorey1981} to this assertion. 
Motivated by the failure of the reduced-minor criterion in the general case, subsequent research has focused on identifying classes of polynomial matrices with specific determinantal structures for which this criterion remains applicable.

One line of research focuses on polynomial matrices with weakly linear determinants. In 2006, Lin et al. \cite{Lin2006} proved that a matrix $F \in K[x_1, \ldots, x_n]^{\ell \times \ell}$ with $\det F = x_n -f(x_1, \ldots, x_{n-1})$ is equivalent to its Smith form $\diag(1, \ldots, 1, \det F)$. Subsequent studies have investigated the equivalence of a polynomial matrix $F$ satisfying $\det F=(x_n-f(x_1,\ldots,x_{n-1}))^t$ to its Smith form $\diag(1,\ldots,1,\det F)$~\cite{Li2022,Li2017}. Liu et al.~\cite{Liu2024} further gave a complete equivalence criterion for matrices with this determinantal structure, and proved that such a matrix is equivalent to its Smith form if and only if its reduced minors of each order generate the unit ideal.

Another line of research focuses on polynomial matrices with univariate determinantal divisors. Li et al.~\cite{Li2019} proved that a matrix $F\in K[x,y]^{\ell\times\ell}$ whose determinant is an irreducible polynomial in $K[x]$ is equivalent to its Smith form. Zheng et al.~\cite{Zheng2023} extended this result by establishing the reduced-minor criterion for a matrix whose determinant is arbitrary positive powers of a univariate irreducible polynomial, and subsequent advances in this direction were obtained in~\cite{Guan2024,Guan2025,Lu2023}. More generally, Lu et al.~\cite{Lu2024} extended the equivalence characterization to multivariate polynomial matrices whose highest-order determinantal divisor is an arbitrary nonzero univariate polynomial.

The two lines of research converge in the study of bivariate polynomial matrices with more general determinantal structures. 
Lu et al.~\cite{Lu2026} proved that a matrix $F\in K[x,y]^{\ell\times\ell}$  whose determinant has degree at most $1$ in $y$ is equivalent to its Smith form if and only if its reduced minors of each order generate the unit ideal. They also constructed a counterexample showing that the reduced-minor condition is not sufficient in general when the determinant has degree greater than one in $y$. Nevertheless, Lu et al.~\cite{Lu2025} established the same equivalence criterion for bivariate polynomial matrices over $K[x,y]$ whose highest-order determinantal divisors are of the form $f(x)(y-g(x))^t$, even for $t\ge2$.
%Notably, Lu et al.~\cite{Lu2026} proved that a bivariate
%polynomial matrix $F \in K[x,y]^{\ell \times \ell}$ whose determinant has degree at most one in $y$ is equivalent
%to its Smith form if and only if the reduced minors
%of each order generate the unit ideal.
%They also constructed a matrix
%$M\in\mathbb Q[x,y]^{2\times2}$ with $\deg_y(\det M)>1$ (\(\deg_y(\det M)\) denotes the degree of \(\det M\) in $y$),
%which is not equivalent to its Smith form. The reduced minors of each order of $M$ generate $\mathbb Q[x,y]$. This shows that the reduced-minor condition is not sufficient in general when \(\deg_y\det M>1\).
%However, Lu et al.~\cite{Lu2025} established
%the same equivalence criterion for bivariate
%polynomial matrices over $K[x,y]$ whose
%highest-order determinantal divisors are of
%the form $f(x)(y-g(x))^t$, even when $t\ge2$.
These results naturally lead us to consider
the following problem.

\begin{problem}\label{pro1}
Let $R=K[x_1,\ldots,x_n]$, where $n\ge2$,
and $F\in R^{\ell\times m}$ have rank $r$.
Let $d_r(F)$ denote the greatest common divisor
of its $r\times r$ minors. Suppose that
$$%\label{eq:detclass}
d_r(F)=f(x_1)(p(x_1)x_n+q(x_1))^t,
$$
where $f,p\in K[x_1]\setminus\{0\}$,
$q\in K[x_1]$, $\gcd(p,q)=1$, and $t>0$.
Is $F$ equivalent to its Smith form if and only if
the reduced minors of each order of $F$ generate the unit ideal in $R$?
\end{problem}

%To address this question, let $R=K[x_1,\ldots,x_{n}]$, $n\ge2$, and let $F\in R^{\ell\times m}$ have rank $r$. Write $d_r(F)$ for the greatest common divisor of its $r\times r$ minors. We consider the class
%\begin{equation}\label{eq:detclass}
%d_r(F)= f(x_1)(p(x_1)x_{n}+q(x_1))^t,
%\end{equation}
%where $f(x_1),p(x_1)\in K[x_1]\setminus\{0\}$, $q(x_1)\in K[x_1]$, \(\gcd(p,q)=1\) and $t$ is
%a nonnegative integer. 
%We formulate the corresponding equivalence problem as follows.
%\begin{problem}\label{pro1}
%Let $F\in R^{\ell\times m}$ be of rank
%$r$ satisfying~\eqref{eq:detclass}.
%What is the necessary and sufficient condition for the equivalence of $F$ and its Smith form?
%\end{problem}

The above problem unifies and generalizes the bivariate cases studied in~\cite{Lu2025,Lu2026}. More precisely, when $n=2$, the specialization $t=1$ recovers the degree-one case considered in~\cite{Lu2026}, whereas the specialization $p\in K^\times$ recovers the result of~\cite{Lu2025}. In this paper, we give an affirmative answer to Problem~\ref{pro1} (see Theorem~\ref{thm:main}) and further extend the equivalence criterion to the case where $q\in K[x_1,\ldots,x_{n-1}]$ and $\langle p,q\rangle=K[x_1,\ldots,x_{n-1}]$, while $p$ remains a nonzero polynomial in $K[x_1]$ (see Theorem~\ref{cor:multivariateq}).

Extending these bivariate results to the multivariate setting requires techniques beyond Euclidean-domain reduction. The main difficulties lie in controlling successive factor extraction over a non-Euclidean coefficient ring and  lifting equivalence from the localized ring to the original polynomial ring.
 To address these difficulties, we first establish a series of rank and block-reduction lemmas that enable successive factor extraction, then combine comaximal factorizations with elementary matrix lifting to establish the equivalence in the bivariate case, and finally employ a local--global principle to pass from the bivariate case to the multivariate case. When $q$ is multivariate, we further construct a polynomial substitution that preserves the linear factor, thereby overcoming the difficulty that direct specialization may alter it.
 
  Our proof of Theorem~\ref{thm:main} is constructive, allowing us to develop an algorithm for Smith form reduction (see Algorithm~\ref{alg:global}). 
  The algorithm determines whether a matrix in this class
is equivalent to its Smith form using polynomial GCD
and Gr\"{o}bner basis computations, and explicitly constructs
the corresponding unimodular transformation matrices
when the criterion holds. We illustrate the algorithm by reducing a trivariate polynomial matrix to its Smith form (see Example \ref{ex:singleworked}).
 
%Our contribution is twofold. 
%From a theoretical perspective, we establish the validity of the reduced-minor criterion for a broader class of multivariate polynomial matrices, allowing arbitrary powers of a linear factor with a possibly nonunit leading coefficient (see Theorem~\ref{thm:main}). We further extend this criterion to the case where the constant term of the linear factor is a multivariate polynomial (see Theorem~\ref{cor:multivariateq}).
%From a computational perspective, we develop a constructive algorithm based on our theoretical results~(see Algorithm~\ref{alg:global}). The algorithm not only decides whether a matrix satisfying the hypotheses of Problem~\ref{pro1} is equivalent to its Smith form using polynomial GCD and Gr\"obner basis computations, but also explicitly constructs the unimodular transformation matrices whenever such an equivalence exists.

%This problem includes both bivariate cases
%studied in \cite{Lu2026, Lu2025}.
%For $n=2$, the case $t=1$ recovers the degree-one case
%of~\cite{Lu2026},
%while $p\in K^\times$
%recovers the result of~\cite{Lu2025}.
%As a further extension, we also investigate
%the case $q\in K[x_1,\ldots,x_{n-1}]$,
%where $\langle p,q\rangle
%=K[x_1,\ldots,x_{n-1}]$.

The rest of this paper is organized as follows. In Section~\ref{sec:preliminaries}, we
introduce the notation and recall some preliminary results on polynomial
matrices. In Section~\ref{sec:mainresults}, we establish the main
Smith equivalence criterion, giving an affirmative answer to Problem~\ref{pro1}. In Section~\ref{sec:algorithm}, we present the corresponding reduction algorithm together with an illustrative example.
In Section~\ref{subsec:extensions}, we extend the main result to a more general class
of linear factors. Some concluding remarks are
given in Section~\ref{sec:conclusions}.

\section{Preliminaries}\label{sec:preliminaries}

Throughout this section, let $R$
be a unique factorization domain (UFD),  and let  $\operatorname{Frac}(R)$ denote the
fraction field of $R$. The {\em rank} of a matrix over $R$ is defined to be its rank
over $\operatorname{Frac}(R)$.

For $0\ne s\in R$, let $R_s=R[1/s]
=\left\{\frac{a}{s^k}:a\in R,\ k\ge0\right\}.$ For a maximal ideal $\mathfrak m$ of $R$, let $R_{\mathfrak m}
=\left\{\frac{a}{b}:a,b\in R,\ b\notin\mathfrak m\right\}.$
In addition,
we denote by $R^{\ell \times m}$ the set of all $\ell \times m$ matrices over
$R$. Let $0_{r\times t}$, $I_r$ denote the
$r\times t$ zero matrix, and 
the $r\times r$ identity matrix, respectively.
For a matrix $F$,  we denote by $F^{\top}$ its transpose
and by $F_{ij}$ its $(i,j)$-entry.
For $a_1,\ldots,a_s\in R$, let $\langle a_1,\ldots,a_s \rangle$ denote the ideal
generated by these elements. Two elements $p,q \in R$ are called  {\em comaximal} if $\langle p,q \rangle = R$.

\begin{definition}\label{def:unimodular}
A matrix $U\in R^{\ell\times \ell}$ is called  {\em unimodular} if $\det U$ is a
unit of $R$.  Similarly,  a row
$(a_1,\ldots,a_m)\in R^{1\times m}$
is called {\em unimodular} if
$
\sum_{i=1}^m a_iR
=\langle a_1,\ldots,a_m\rangle=R.
$
\end{definition}

Let $\mathrm{GL}_\ell(R)$ denote the general linear group of all $\ell\times \ell$ unimodular matrices over $R$,  and let $\mathrm{SL}_\ell(R)$ denote its subgroup
consisting of matrices with determinant $1$. An {\em elementary matrix} is  a matrix of the form
$E_{ij}(c)=I_\ell+ce_{ij}$, where $i\ne j$, $c \in {R}$ and $e_{ij}$  is
the $\ell\times\ell$
matrix whose only non-zero entry is 1 at position $(i,j)$.
 Let $E_\ell({R})$ denote the subgroup of $\mathrm{SL}_\ell(R)$ generated
by elementary matrices.

\begin{definition}\label{def:equivalence}
 Two matrices $F,G\in R^{\ell \times m}$ are said to be
{\em equivalent} over $R$ if there exist $U\in\mathrm{GL}_\ell(R)$ and
$V\in\mathrm{GL}_m(R)$ such that $UFV=G$.  In this case, we write $F\sim_R G$.
\end{definition}

\begin{definition}\label{def:minors}
Let $F\in R^{\ell\times m}$ be of rank $r>0$.
For $1\le i \le r$, let $a_1,\ldots,a_\beta$
be all the $i\times i$ minors of $F$, where $\beta=\binom{\ell}{i}\binom{m}{i}.$
We denote by $I_i(F)$ the ideal generated by these minors,
that is, $I_i(F)=\langle a_1,\ldots,a_\beta\rangle.$
Let $d_i(F)$ be a greatest common divisor of
$a_1,\ldots,a_\beta$. Since $i\le r$, we have $d_i(F)\ne 0$.
Writing
\[
a_j=d_i(F)b_j,\qquad j=1,\ldots,\beta,
\]
we call $b_1,\ldots,b_\beta$ the
\emph{$i\times i$ reduced minors} of $F$.
The ideal generated by these reduced minors is denoted
by $J_i(F)$, that is, $
J_i(F)=\langle b_1,\ldots,b_\beta\rangle.$
\end{definition}

%In a UFD, greatest common divisors are unique up to multiplication by a unit. Throughout this paper, we omit these unit factors when writing determinantal divisors and invariant factors. 
%It follows directly from the definitions that
Although $d_i(F)$ is unique only up to multiplication
by a unit of $R$, the ideal $J_i(F)$ is well defined. By the above definition, for $1\le i\le r$, 
\begin{equation}\label{eq:principalideals}
 I_i(F)=d_i(F)J_i(F),\,
 J_i(F)=R\ \Longleftrightarrow\ I_i(F)=\langle d_i(F)\rangle.
\end{equation}
For $i>r$, all $i\times i$ minors of $F$ vanish, so $I_i(F)=(0)$.
A matrix $F\in R^{\ell\times m}(\ell \le m)$ is called {\em zero left prime
(ZLP)} if $I_\ell(F)=R$.

\begin{definition}\label{def:smith}
Let $F\in R^{\ell\times m}$ be of rank $r$.
Set $d_0(F)=1$. For $1\le i\le r$, we call the elements
$\sigma_i=d_i(F)/d_{i-1}(F)$
 the nonzero \emph{invariant factors} of $F$.
The \emph{Smith form} of $F$ is defined as
\begin{equation}\label{eq:smithshape}
S_F=
\begin{pmatrix}
\diag(\sigma_1,\ldots,\sigma_r)&0_{r\times(m-r)}\\
0_{(\ell-r)\times r}&0_{(\ell-r)\times(m-r)}
\end{pmatrix}.
\end{equation}
If $r=0$, we set $S_F=0_{\ell\times m}$.
\end{definition}

The invariant factors $\sigma_1,\ldots,\sigma_r$ as given above
belongs to $R$ and satisfy  $\sigma_1\mid\sigma_2\mid\cdots\mid\sigma_r.$
Furthermore, they are uniquely determined up to
multiplication by units of $R$.

\begin{lemma}\label{lem:invariance}
Let $F\in R^{\ell\times m}$.
If $F=GH$ with $G\in R^{\ell\times s}$
and $H\in R^{s\times m}$, then
$I_i(F)\subseteq I_i(G)$ and
$I_i(F)\subseteq I_i(H)$ for every $i\ge1$.
Moreover, if $F\sim_R F'$ for some
$F'\in R^{\ell\times m}$, then
$I_i(F)=I_i(F')$, $d_i(F)=d_i(F')$, and
$J_i(F)=J_i(F')$ for every nonzero order.
\end{lemma}

\begin{proof}
By the Cauchy-Binet formula, every $i\times i$
minor of $GH$ is an $R$-linear combination
of the $i\times i$ minors of both $G$ and $H$. Hence
$I_i(F)\subseteq I_i(G)$ and
$I_i(F)\subseteq I_i(H)$.

If $F\sim_R F'$, then there exist two
unimodular matrices $U\in R^{\ell\times \ell}$ and $V \in R^{m\times m}$ such that $F=UF'V$.
So
$I_i(F)\subseteq I_i(F')$.
Similarly, $F'=U^{-1}FV^{-1}$ implies $I_i(F')\subseteq I_i(F)$. Thus $I_i(F)=I_i(F')$, which
implies $d_i(F)=d_i(F')$ and
$J_i(F)=J_i(F')$.
\end{proof}

\begin{lemma}\label{lem:blockideals}
Let $B\in R^{m\times m}$ and
$a_1,\ldots,a_k\in R\setminus\{0\}$ satisfy $a_1\mid\cdots\mid a_k$, where $k\ge1$.
Suppose that every entry of $B$ is divisible by $a_k$.
%Let
Set $
M=\diag(a_1,\ldots,a_k,B)$.
%\in R^{(k+m)\times(k+m)}.
Then
$
I_{k+j}(M)
=\langle a_1\cdots a_k\rangle I_j(B)
$  for $1\le j\le m$.
\end{lemma}
\begin{proof}
Set $h=a_1\cdots a_k$. For every $j\times j$ minor
$\delta$ of $B$, $h\delta$ is a $(k+j)\times(k+j)$
minor of $M$. Hence
\[
hI_j(B)\subseteq I_{k+j}(M).
\]

Conversely, let $\alpha$ be a nonzero
$(k+j)\times(k+j)$ minor of $M$, with row
and column index sets $\mathcal I$ and
$\mathcal J$, respectively.
Since $M$ is block diagonal, we have
\[
\mathcal I\cap\{1,\ldots,k\}
=\mathcal J\cap\{1,\ldots,k\}
=\{i_1,\ldots,i_s\},
\qquad i_1<\cdots<i_s.
\]
If $s=0$, then $\alpha$ is a
$(k+j)\times(k+j)$ minor of $B$.
By the Laplace expansion and $h\mid a_k^k$,
we obtain
\[
\alpha\in a_k^k I_j(B)
\subseteq hI_j(B).
\]
In the following, we may assume $s\ge1$.
Let $D=\diag(a_{i_1},\ldots,a_{i_s})$.
After reordering rows and columns,
the selected submatrix has diagonal blocks
$D$ and a $(k+j-s)\times(k+j-s)$
submatrix $B_1$ of $B$.
%Therefore,
So
\begin{equation}\label{eq:block-minor}
\alpha
=\pm\det\begin{pmatrix}
D&\\
&B_1
\end{pmatrix}
=\pm\left(\prod_{t=1}^s a_{i_t}\right)\det(B_1).
\end{equation}
Since every entry of $B_1$ is divisible by $a_k$,
the Laplace expansion gives
\[
\det(B_1)\in a_k^{k-s}I_j(B).
\]
Let $d$ be the product of the remaining $k-s$
elements among $a_1,\ldots,a_k$.
Since each of these elements divides $a_k$,
we have $d\mid a_k^{k-s}$, and hence
\[
\det(B_1)\in dI_j(B).
\]
%Combining
%$h=\left(\prod_{t=1}^s a_{i_t}\right)\cdot d$
%with \eqref{eq:block-minor}, 
Combining this with \eqref{eq:block-minor} and noting that $h=d\prod_{t=1}^s a_{i_t}$,
we obtain
$\alpha\in hI_j(B)$.
Thus $I_{k+j}(M)\subseteq hI_j(B)$.
\end{proof}

\begin{lemma}[\cite{Lu2024}]\label{thm:univariate}
Let $\mathcal D$ be a principal ideal domain and $F\in \mathcal D[x_1,\ldots,x_n]^{\ell\times m}$ have rank
$r>0$ and $d_r(F)\in\mathcal D\setminus\{0\}$.
Then $F$ is equivalent to its Smith form if and only if
$J_i(F)=\mathcal D[x_1,\ldots,x_n]$ for $1\le i\le r$.
\end{lemma}

%The passage from local transformations to polynomial transformations uses a comparison with specialization at zero. The precise form of this comparison matters.
\begin{lemma}[\cite{Gabber2002}]\label{Gabber}
Let $K$ be a field and
$p\in K[x_1]\setminus\{0\}$.
Then every finitely generated projective module
over $K[x_1,\ldots,x_n]_p$ is free.
\end{lemma}

%The following lemma gives a local Smith reduction under the reduced-minor condition.

\begin{lemma}\label{lem:localsmith}
Let  $N\in R^{a\times b}$ have rank $r$. If $J_i(N)=R$ for $1\le i\le r$, then $N\sim_{R_{\mathfrak m}} S_N$ for every maximal ideal $\mathfrak m$, where $S_N$ is the Smith form of $N$.
\end{lemma}
\begin{proof}
Fix a maximal ideal $\mathfrak m$ of $R$. We work over
$R_{\mathfrak m}$ and proceed by induction on $r$.
If $r=0$, then $N=0$. Suppose that $r>0$, and let
$\sigma_i=d_i(N)/d_{i-1}(N)$ for $1\le i\le r$.
Set $N_1=N/\sigma_1$.
Since $J_1(N)=R$, the entries of $N_1$ generate
$R_{\mathfrak m}$, we have that  $N_1$ contains a unit entry.
By suitable row and column permutations, we obtain
\[
U_0N_1V_0=
\begin{pmatrix}
u&\rho\\
\gamma&C
\end{pmatrix},
\]
where $U_0,V_0$ are permutation matrices, $u\in R_{\mathfrak m}^{\times}$, $\rho\in R_{\mathfrak m}^{1\times (b-1)}$ and $\gamma\in R_{\mathfrak m}^{(a-1)\times 1}$.
Set
\[
U_1=
\begin{pmatrix}
u^{-1}&0_{1\times (a-1)}\\
-u^{-1}\gamma&I_{a-1}
\end{pmatrix},
\qquad
V_1=
\begin{pmatrix}
1&-u^{-1}\rho\\
0_{(b-1)\times 1}&I_{b-1}
\end{pmatrix}.
\]
%It is clear that $U_1$ and $V_1$ are unimodular matrices. We can obtain
Clearly, $U_1$ and $V_1$ are unimodular, and direct computation yields
\begin{equation}\label{eq:localsmith-reduction}
U_1U_0N_1V_0V_1=
\begin{pmatrix}
1&\\
&B
\end{pmatrix},
\end{equation}
where $B=C-u^{-1}\gamma\rho$. Since unimodular transformations preserve rank, we have $\rank B=r-1$.
If $r=1$, then $B=0$, and the conclusion follows.
Assume henceforth that $r>1$.
For $1\le j<r$, Laplace expansion gives
\[
I_{j+1}\!\left(
\begin{pmatrix}
1&\\
&B
\end{pmatrix}
\right)=I_j(B).
\]
Since $I_{j+1}(N)=\langle d_{j+1}(N)\rangle R_{\mathfrak m}$
and $N_1=N/\sigma_1$, we obtain
$
I_j(B)=
\langle d_{j+1}(N)/\sigma_1^{j+1}\rangle R_{\mathfrak m}.
$
Consequently, the nonzero invariant factors of $B$
 can be chosen as
$\sigma_2/\sigma_1,\ldots,\sigma_r/\sigma_1$,
and $J_j(B)=R_{\mathfrak m}$ for $1\le j<r$.
%Since $R_{\Mathfrak M}$ Is A Ufd, The Induction
%Hypothesis Applies To $B$. Thus 
By the induction hypothesis, there exist
$\widetilde U\in\GL_{a-1}(R_{\mathfrak m})$ and
$\widetilde V\in\GL_{b-1}(R_{\mathfrak m})$ such that
$\widetilde UB\widetilde V=S_B$.
Set
\[
U=\diag(1,\widetilde U)U_1U_0,
\qquad
V=V_0V_1\diag(1,\widetilde V).
\]
Restoring the scalar factor $\sigma_1$ in
\eqref{eq:localsmith-reduction} gives
$
UNV=
\begin{pmatrix}
\sigma_1&\\
&\sigma_1S_B
\end{pmatrix}
=S_N.
$
\end{proof}
%\begin{proof}
%Fix a maximal ideal $\mathfrak m$ of $R$. We work over
%$R_{\mathfrak m}$ and proceed by induction on $r$. If $r=0$, then
%$N=0$. Suppose that $r>0$, and let
%$\sigma_i=d_i(N)/d_{i-1}(N)$ for $i=1,\ldots,r$.
%Since $J_1(N)=R$, the entries of $N/\sigma_1$ generate
%$R_{\mathfrak m}$, so one of them is a unit. Moving this entry to
%position $(1,1)$, scaling it to $1$, and clearing its row and column
%gives $N/\sigma_1\sim\operatorname{diag}(1,B)$, where
%$B\in R_{\mathfrak m}^{(a-1)\times(b-1)}$.
%
%For $1\leq j<r$, Laplace expansion gives
%$I_{j+1}(\operatorname{diag}(1,B))=I_j(B)$.
%Since $I_{j+1}(N)=(d_{j+1}(N))R_{\mathfrak m}$, it follows that
%$I_j(B)=(d_{j+1}(N)/\sigma_1^{j+1})R_{\mathfrak m}$.
%Thus the nonzero invariant factors of $B$ are
%$\sigma_2/\sigma_1,\ldots,\sigma_r/\sigma_1$, and $J_j(B)=R_{\mathfrak m}$. By induction, $B$ is equivalent to its Smith
%form. Restoring the scalar factor $\sigma_1$ gives
%$N\sim S_N$ over $R_{\mathfrak m}$.
%\end{proof}

The following local-global principle, due to Vaserstein, plays an important role in matrix equivalence.
\begin{lemma}[\cite{Kunz1985}]\label{thm:localglobal}
Let $R$ be a commutative ring and $N(z)\in R[z]^{\ell \times m}$. If $N(z)\sim_{R_{\mathfrak m}[z]} N(0)$ for every maximal ideal $\mathfrak m$ of $R$, then $N(z)\sim_{R[z]} N(0)$.
\end{lemma}

%, Chapter IV, Theorem 1.18
%By Gabber's theorem~\cite[Theorem 2.1]{Gabber2002}
%(see also~\cite[Theorem 2.3]{KeshariLokhande}),
%every finitely generated projective $A$-module is free.

%The following result is due to Gabber.

%\section{Smith equivalence theory}\label{sec:mainresults}
\section{ A criterion for Smith form equivalence}\label{sec:mainresults}

In this section, we give an affirmative answer to Problem~\ref{pro1}.  We retain the notation and terminology introduced in Section~\ref{sec:preliminaries}. Unless stated otherwise, let
$R=K[x_1,\ldots,x_n]$ and
$R_0=K[x_1,x_n]$, where $K$ is a field
and $n\ge2$.
Let $p,q\in K[x_1]$ satisfy
$p\ne0$ and $\gcd(p,q)=1$, and set
$\varphi=px_n+q$.
Let $\Lambda=R_p$ and
$S=K[x_1,\ldots,x_{n-1}]_p$.
Since $p$ is invertible in $\Lambda$,
the identity $x_n=(\varphi-q)/p$
gives $\Lambda=R_p=S[\varphi]$.
Clearly, $\varphi$ is irreducible in $R$.

To begin with, we give two preliminary lemmas on unimodular completion and block reduction over $\Lambda$, which will be used in the sequel.

%The following lemmas provide the matrix reductions
%over $\Lambda$ needed in the subsequent proofs.
\begin{lemma}\label{lem:completion}
Let $L\in \Lambda^{r\times s}$ satisfy $I_r(L)=\Lambda$.
Then there exists $V\in\GL_s(\Lambda)$ such that
$LV=(I_r,0)$.
If $B\in \Lambda^{\ell\times\ell}$ has rank $k>0$
and $I_k(B)=\Lambda$, then there exist
$P,Q\in\GL_\ell(\Lambda)$ such that
$PBQ=\diag(I_k,0)$.
\end{lemma}

\begin{proof}
Since $I_r(L)=\Lambda$, the map $L:\Lambda^s\to \Lambda^r$ is
surjective. Choose $v_i\in \Lambda^s$ with $Lv_i=e_i$
for $1\le i\le r$, where $e_1,\ldots,e_r$ are
the standard basis columns of $\Lambda^r$. Then
\[
\Lambda^s=\Lambda v_1\oplus\cdots\oplus \Lambda v_r\oplus\ker L.
\]
Thus $\ker L$ is finitely generated projective,
and hence free by Lemma \ref{Gabber}.
Let $w_1,\ldots,w_{s-r}$ be a $\Lambda$-basis of
$\ker L$, and set
\[
V=\begin{pmatrix}
v_1&\cdots&v_r&w_1&\cdots&w_{s-r}
\end{pmatrix}.
\]
The columns of $V$ form a $\Lambda$-basis of $\Lambda^s$,
so $V\in\GL_s(\Lambda)$ and
\[
LV=(I_r,0).
\]

For the second assertion, if $k=\ell$, take
$P=B^{-1}$ and $Q=I_\ell$. Assume that
$0<k<\ell$. For every maximal ideal $\mathfrak m$
of $\Lambda$, the conditions $I_k(B)=\Lambda$ and
$\rank B=k$ give
\[
B\sim_{\Lambda_{\mathfrak m}}\diag(I_k,0).
\]
Hence $\operatorname{im}B$, $\ker B$, and
$\operatorname{coker}B$ are locally free.
Since $\Lambda$ is Noetherian, these modules are
finitely presented and hence projective.
By Lemma \ref{Gabber}, they are free.

%Let $b_1,\ldots,b_k$ be a $\Lambda$-basis of
%$\operatorname{im}B$, and let
%$z_1,\ldots,z_{\ell-k}$ be a $\Lambda$-basis of
%$\ker B$. 
Let $b_1,\ldots,b_k$ and $z_1,\ldots,z_{\ell-k}$ be $\Lambda$-bases of $\operatorname{im} B$ and $\ker B$, respectively.
Choose $u_i\in \Lambda^\ell$ such that
$Bu_i=b_i$ for $1\le i\le k$. Then
\[
Q=\begin{pmatrix}
u_1&\cdots&u_k&z_1&\cdots&z_{\ell-k}
\end{pmatrix}
\]
belongs to $\GL_\ell(\Lambda)$, since its columns
form a $\Lambda$-basis of $\Lambda^\ell$.

Let $\overline c_1,\ldots,\overline c_{\ell-k}$
be a $\Lambda$-basis of $\operatorname{coker}B$,
and choose lifts $c_j\in \Lambda^\ell$.
Since the $b_i$ form a basis of
$\operatorname{im}B$ and the classes of the
$c_j$ form a basis of the quotient, the matrix
\[
C=\begin{pmatrix}
b_1&\cdots&b_k&c_1&\cdots&c_{\ell-k}
\end{pmatrix}
\]
belongs to $\GL_\ell(\Lambda)$. Taking $P=C^{-1}$,
we obtain
\[
PBQ
=C^{-1}\begin{pmatrix}
b_1&\cdots&b_k&0&\cdots&0
\end{pmatrix}
=\diag(I_k,0).
\]
\end{proof}

%For a rectangular or rank-deficient matrix, the following lemma
%reduces the problem to a nonsingular square block by unimodular
%transformations. This plays the same role as the usual ZLP
%reduction in the Lin-Bose framework, while preserving the original
%matrix dimensions and all nonzero determinantal ideals.
\begin{lemma}\label{lem:squareblock}
Suppose that $F\in \Lambda^{\ell\times m}$ has rank $r>0$
and $J_i(F)=\Lambda$ for $1\le i\le r$.
Then there are $P\in\GL_\ell(\Lambda)$ and
$Q\in\GL_m(\Lambda)$ such that
\begin{equation}\label{eq:squareblock}
PFQ=
\begin{pmatrix}
G&0_{r\times(m-r)}\\
0_{(\ell-r)\times r}&0_{(\ell-r)\times(m-r)}
\end{pmatrix},
\end{equation}
where $G\in \Lambda^{r\times r}$ satisfies
$\det G=d_r(F)$.
Moreover, $I_i(G)=I_i(F)$ for $1\le i\le r$.
\end{lemma}

\begin{proof}
Let $E=\operatorname{Frac}(\Lambda)$ and
$L=\Lambda^\ell\cap FE^m$.
Since $\Lambda$ is Noetherian, $L$ is finitely generated.
For every maximal ideal $\mathfrak m$ of $\Lambda$,
clearing a common denominator outside
$\mathfrak m$ gives
$L_{\mathfrak m}=\Lambda_{\mathfrak m}^{\ell}\cap FE^m$.
By Lemma~\ref{lem:localsmith}, there exist
$P_{\mathfrak m}\in\GL_\ell(\Lambda_{\mathfrak m})$
and $Q_{\mathfrak m}\in\GL_m(\Lambda_{\mathfrak m})$ such that
\[
P_{\mathfrak m}FQ_{\mathfrak m}
=\begin{pmatrix}
\operatorname{diag}(\sigma_1,\ldots,\sigma_r)&0_{r\times(m-r)}\\
0_{(\ell-r)\times r}&0_{(\ell-r)\times(m-r)}
\end{pmatrix},
\]
where $\sigma_1,\ldots,\sigma_r$ are the nonzero invariant factors
of $F$. Since $Q_{\mathfrak m}$ is invertible over $E$,
the above Smith reduction gives
$P_{\mathfrak m}FE^m=E^r\oplus0$. Hence
\[
P_{\mathfrak m}L_{\mathfrak m}
=\Lambda_{\mathfrak m}^{\ell}\cap P_{\mathfrak m}FE^m
=\Lambda_{\mathfrak m}^r\oplus0
=\Lambda_{\mathfrak m}e_1\oplus\cdots\oplus \Lambda_{\mathfrak m}e_r,
\]
where $e_1,\ldots,e_\ell$ are the standard basis
vectors of $\Lambda_{\mathfrak m}^\ell$.
Thus $L$ and $\Lambda^\ell/L$ are locally free of ranks
$r$ and $\ell-r$, respectively. 
Consequently, both are finitely generated projective $\Lambda$-modules, and hence free by Lemma~\ref{Gabber}.
%They are therefore
%finitely generated projective modules and hence free by Lemma \ref{Gabber}.

Let $u_1,\ldots,u_r$ be a $\Lambda$-basis of $L$. Choose
$v_1,\ldots,v_{\ell-r}\in \Lambda^\ell$ such that
$v_1+L,\ldots,v_{\ell-r}+L$ form a $\Lambda$-basis of $\Lambda^\ell/L$.
Then
\[
\Lambda^\ell=\Lambda u_1\oplus\cdots\oplus \Lambda u_r
\oplus \Lambda v_1\oplus\cdots\oplus \Lambda v_{\ell-r}.
\]
Thus $u_1,\ldots,u_r,v_1,\ldots,v_{\ell-r}$
form a $\Lambda$-basis of $\Lambda^\ell$. Consequently,
\[
T=\begin{pmatrix}
u_1&\cdots&u_r&v_1&\cdots&v_{\ell-r}
\end{pmatrix}
\in\GL_\ell(\Lambda).
\]
Every column of $F$ lies in
$L$, so there is a matrix $F_1\in \Lambda^{r\times m}$ satisfying
$
F=\begin{pmatrix}u_1&\cdots&u_r\end{pmatrix}F_1.
$
Set $P=T^{-1}$. Since the first $r$ columns of $T$ are
$u_1,\ldots,u_r$, we obtain
\begin{equation}\label{eq:squareblock-left}
PF=\begin{pmatrix}F_1\\0_{(\ell-r)\times m}\end{pmatrix}.
\end{equation}
In particular, $F_1$ has rank $r$. Adjoining zero rows does not
change the nonzero determinantal ideals, so
Lemma~\ref{lem:invariance} gives $I_i(F_1)=I_i(F)$ and
$J_i(F_1)=\Lambda$ for $1\le i\le r$.

Since $J_i(F_1^\top)=J_i(F_1)=\Lambda$ for
$1\le i\le r$, the same argument applies
to $F_1^\top$. Let $L'=\Lambda^m\cap F_1^\top E^r$.
Then $L'$ and $\Lambda^m/L'$ are free of ranks $r$ and
$m-r$, respectively. Choosing a basis of $L'$
and lifting a basis of $\Lambda^m/L'$ yields
$W\in\GL_m(\Lambda)$ such that
\[
W^{-1}F_1^\top=
\begin{pmatrix}
C\\
0_{(m-r)\times r}
\end{pmatrix},
\]
where $C\in \Lambda^{r\times r}$.
Set $Q=(W^{-1})^\top$ and $G=C^\top$. Then
$
F_1Q=\begin{pmatrix}
G&0_{r\times(m-r)}
\end{pmatrix}.
$
Combined with \eqref{eq:squareblock-left}, \eqref{eq:squareblock} follows. Since $P,Q$ are unimodular,
we have
$
I_i(G)=I_i(F_1)=I_i(F)$
for $1\le i\le r.$ In particular, $\langle\det G\rangle
=\langle d_r(F)\rangle$, so $G$ can be chosen such that $\det G=d_r(F)$.
\end{proof}

\begin{figure}[htbp]
\centering
\resizebox{0.95\linewidth}{!}{%
\begin{tikzpicture}[
  stage/.style={draw,rounded corners=2pt,align=center,text width=7.4cm,inner sep=5pt,font=\small},
  note/.style={font=\footnotesize,align=center,inner sep=3pt},
  flow/.style={->,>=latex,semithick}
]

% Section 3.1
\node[stage] (A) at (0,0) {\textbf{Section~\ref{subsec:factorization}}\\ Coprime matrix factorization (Lemma~\ref{lem:splitting})\\ Coefficient-ring reduction (Proposition~\ref{prop:coeff})};

% Section 3.2
\node[stage] (B) at (0,-2.75) {\textbf{Section~\ref{subsec:monic}}\\ Smith form equivalence over $\Lambda$\\ (Theorem~\ref{thm:mixed})};

% Section 3.3
\node[stage] (C) at (0,-5.55) {\textbf{Section~\ref{subsec:bivariate}}\\ Smith form equivalence over $R_0$\\ (Theorem~\ref{thm:bivariate})};

% Section 3.4
\node[stage] (D) at (0,-7.85) {\textbf{Section~\ref{subsec:multivariate}}\\ Smith form equivalence over $R$\\ (Theorem~\ref{thm:main})};

% Main proof route
\draw[flow] (A.south) -- node[note,right] {Successive extraction of $\varphi$} (B.north);

\draw[flow] (B.south) -- node[note,right] {Chinese remainder theorem\\ and elementary matrix lifting} (C.north);

\draw[flow] (C.south) -- (D.north);

% Comaximality
\draw[flow] (A.west) -- (-4.45,0) -- node[note,left] {Comaximality\\ (Lemma~\ref{lem:support})} (-4.45,-5.55) -- (C.west);

% Local-global reduction
\draw[flow] (B.east) -- (4.45,-2.75) -- node[note,right] {Local--global\\ principle} (4.45,-7.85) -- (D.east);

\end{tikzpicture}%
}
\caption{Logical structure of the proof of Theorem~\ref{thm:main}.}
\label{fig:proof}
\end{figure}
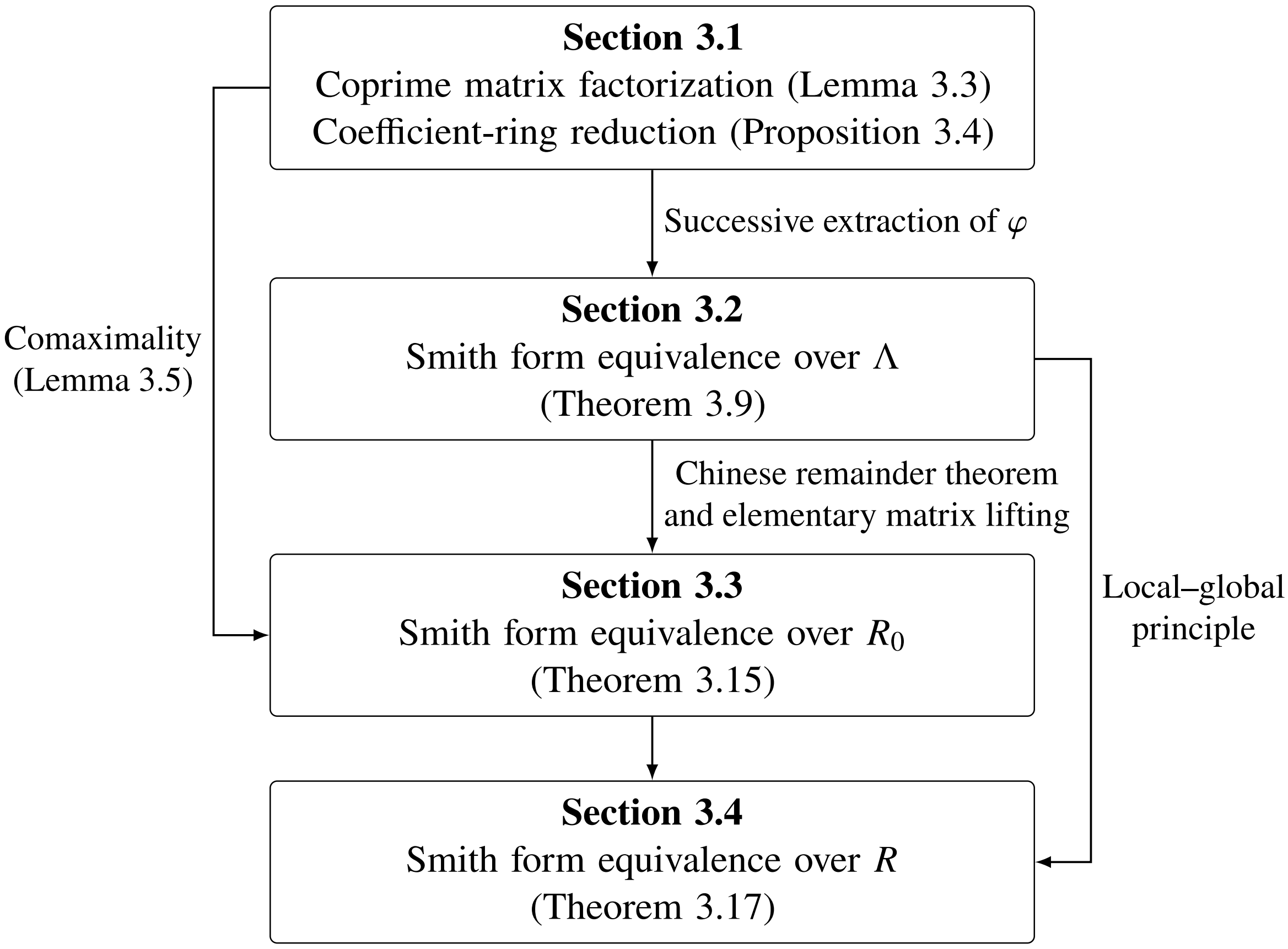

 The overall proof strategy of our main result is outlined in Figure~\ref{fig:proof}. 
In Section~\ref{subsec:factorization}, we give preliminary results on coprime matrix factorizations, coefficient-ring reduction, and comaximality. Using the first two results, we show the Smith form equivalence criterion over $\Lambda$ in Section~\ref{subsec:monic} through successive extraction of $\varphi$. Combining this localized result with the comaximality relations, we recover equivalence over the bivariate polynomial ring $R_0$ in Section~\ref{subsec:bivariate}. Finally, we use the localized result again, together with a local--global principle, to reduce the multivariate problem to the bivariate case in Section~\ref{subsec:multivariate}, thereby completing the proof of Theorem~\ref{thm:main}.

\subsection{Coprime factorization and localization}\label{subsec:factorization}

%We first establish a factorization for matrices with determinant
%$fh$, where $\gcd(f,h)=1$. %The elements $a$ and $b$ are not required to generate the unit ideal.

First, we show how a coprime factorization of the determinant induces a matrix factorization while preserving the reduced-minor criterion.

\begin{lemma}\label{lem:splitting}
%Let $\Lambda=R_p$, where $0\ne p\in K[x_1]$.
Suppose that $F\in \Lambda^{\ell\times\ell}$ satisfies
$\det F=fh\ne0$, $\gcd(f,h)=1$, and
$J_i(F)=\Lambda$ for $1\le i\le\ell$.
Let $\sigma_1,\ldots,\sigma_\ell$ be the invariant
factors of $F$, and write
$\sigma_i=\alpha_i\beta_i$, where
$\alpha_i\mid f$ and $\beta_i\mid h$.
Then $F=GH$ for matrices $G,H\in \Lambda^{\ell\times\ell}$
with $\det G=f$, $\det H=h$, and
$I_i(G)=\langle \alpha_1\cdots\alpha_i\rangle $ and
$I_i(H)=\langle \beta_1\cdots\beta_i\rangle $ for $1\le i\le\ell$.
In particular, $J_i(G)=J_i(H)=\Lambda$ for $1\le i\le\ell$.
\end{lemma}

\begin{proof}
Let $D_\alpha=\diag(\alpha_1,\ldots,\alpha_\ell)$ and
$D_\beta=\diag(\beta_1,\ldots,\beta_\ell)$, so that
$\det D_\alpha=f$ and $\det D_\beta=h$.
Consider the submodule
\begin{equation}\label{eq:splitmodule}
L=\{v\in \Lambda ^\ell:hv\in F\Lambda ^\ell\}.
\end{equation}
Since $\Lambda $ is Noetherian, $L$ is finitely generated
and finitely presented. Fix a maximal ideal $\mathfrak m$ of $\Lambda $.
By Lemma~\ref{lem:localsmith}, there exist
$P_{\mathfrak m},Q_{\mathfrak m}\in\GL_\ell(\Lambda _{\mathfrak m})$
such that
\begin{equation}\label{eq:split-factorization}
F=P_{\mathfrak m}D_\alpha D_\beta Q_{\mathfrak m}.
\end{equation}
Clearing a common denominator outside $\mathfrak m$
in a relation $hv=Fw$ gives
\[
L_{\mathfrak m}
=\{v\in \Lambda _{\mathfrak m}^{\ell}:
hv\in F\Lambda _{\mathfrak m}^{\ell}\}.
\]
Write $v=P_{\mathfrak m}z$, where
$z=(z_1,\ldots,z_\ell)^\top$.
Since $Q_{\mathfrak m}$ is unimodular,
$hv\in F\Lambda _{\mathfrak m}^{\ell}$ if and only if
$\alpha_i\beta_i\mid hz_i$ for every $i$.
As $\beta_i\mid h$ and
$\gcd(\alpha_i,h/\beta_i)=1$, this is equivalent to
$\alpha_i\mid z_i$ for every $i$. Hence
\begin{equation}\label{eq:splitlocal}
L_{\mathfrak m}=P_{\mathfrak m}D_\alpha \Lambda _{\mathfrak m}^{\ell}.
\end{equation}
By \eqref{eq:splitlocal} and
$\det(P_{\mathfrak m}D_\alpha)\ne0$,
the columns of $P_{\mathfrak m}D_\alpha$
form a $\Lambda _{\mathfrak m}$-basis of
$L_{\mathfrak m}$.
Thus $L$ is locally free of rank $\ell$.
Since $L$ is finitely presented and locally free,
it is projective. By Lemma \ref{Gabber}, $L$ is free.

Choose a $\Lambda $-basis $g_1,\ldots,g_\ell$ of $L$,
and set
$
G=\begin{pmatrix}g_1&\cdots&g_\ell\end{pmatrix}.
$
Since $F\Lambda ^\ell\subseteq L$, there exists
$H\in \Lambda ^{\ell\times\ell}$ such that $F=GH$.
For every maximal ideal $\mathfrak m$, the columns
of $G$ and $P_{\mathfrak m}D_\alpha$ are two
$\Lambda _{\mathfrak m}$-bases of $L_{\mathfrak m}$.
Hence there exists
$V_{\mathfrak m}\in\GL_\ell(\Lambda _{\mathfrak m})$
such that
$
G=P_{\mathfrak m}D_\alpha V_{\mathfrak m}.
$
Combining $F=GH$ with \eqref{eq:split-factorization},
we obtain
\[
P_{\mathfrak m}D_\alpha V_{\mathfrak m}H
=P_{\mathfrak m}D_\alpha D_\beta Q_{\mathfrak m}.
\]
Since $\det(P_{\mathfrak m}D_\alpha)\ne0$,
we have
$
H=V_{\mathfrak m}^{-1}D_\beta Q_{\mathfrak m}.
$
Therefore, for $1\le i\le\ell$,
\[
I_i(G)\Lambda _{\mathfrak m}
=\langle \alpha_1\cdots\alpha_i\rangle \Lambda _{\mathfrak m},
\qquad
I_i(H)\Lambda _{\mathfrak m}
=\langle \beta_1\cdots\beta_i\rangle \Lambda _{\mathfrak m}.
\]
Since $\mathfrak m$ is arbitrary, these ideal
equalities hold over $\Lambda $.
 Since $\det F=fh$, we have
$\det G=f$ and $\det H=h$. It is clear that $J_i(G)=J_i(H)=\Lambda$ for $1\le i\le\ell$.
\end{proof}

Next, we prove that the reduced-minor criterion guarantees Smith form equivalence when the highest-order determinantal divisor lies in $K[x_1]_p$.

\begin{proposition}\label{prop:coeff}
Let  $N\in \Lambda^{\ell \times m}$ have rank $r$. If $d_r(N)\in K[x_1]_p$ and $J_i(N)=\Lambda$ for $1\le i\le r$, then $N\sim_\Lambda S_N$.
\end{proposition}

\begin{proof}
Since $K[x_1]_p$ is a principal ideal domain and
$\Lambda=K[x_1]_p[x_2,\ldots,x_n]$,
the conclusion follows directly from Lemma~\ref{thm:univariate}.
\end{proof}

To prepare for the subsequent bivariate lifting argument, we partition the irreducible factors of $f$ into those that divide $p$ and those that do not, which yields the following comaximality relations.

\begin{lemma}\label{lem:support}
Let $0\ne f\in K[x_1]$ and set $f=gh$, where every irreducible factor of $g$ divides $p$
and $\gcd(h,p)=1$.
Then, for every $t\ge0$,
\begin{equation}\label{eq:comaximal}
\langle p,\varphi\rangle=R,\qquad
\langle p,h\varphi^t\rangle=R,\qquad
\langle g,h\varphi^t\rangle=R.
\end{equation}
\end{lemma}

\begin{proof}
Choose $a,b\in K[x_1]$ such that $ap+bq=1$.
Since $q=\varphi-px_n$, we have
$p(a-bx_n)+b\varphi=1$, which gives
$\langle p,\varphi\rangle=R$.
Since $\gcd(h,p)=1$,  $h$ is
invertible modulo $p$. Hence
$\langle p,h\varphi^t\rangle=R$.
Every irreducible factor of $g$ divides $p$,
so $g\mid p^s$ for some $s\ge0$.
It follows that
\[
R=\langle p^s,h\varphi^t\rangle
\subseteq\langle g,h\varphi^t\rangle
\subseteq R.
\]
Therefore, $\langle g,h\varphi^t\rangle=R$.
%This completes the proof.
\end{proof}

%\Needspace{12\baselineskip}
\subsection{Smith reduction over the localized polynomial ring}\label{subsec:monic}
In this subsection, we establish the Smith-equivalence criterion
over the localized polynomial ring $\Lambda$ for matrices with determinants
of the form $a\varphi^t$. Our approach relies on the successive extraction of $\varphi$ through block reduction and rank control. Throughout the subsection, $M(0)$ denotes
the evaluation of a matrix $M$ over $\Lambda$
at $\varphi=0$, equivalently,
at $x_n=-q/p$.
%Throughout this subsection, evaluation at $\varphi=0$ means substituting $x_n=-q/p$.

\begin{lemma}\label{lem:uniform}
Let $G=\diag(g_1,\ldots,g_\ell)$,
$E_k=\diag(I_k,\varphi I_{\ell-k})$,
and $N=GUE_k$, where $g_1,\dots, g_\ell$ are nonzero elements of
$K[x_1]_p$ satisfying $g_1\mid\cdots\mid g_\ell$, $U\in\GL_\ell(S)$
and $0\le k<\ell$.
If $I_i(N)=\langle g_1\cdots g_i\rangle $ for
$1\le i\le k$, then
\[
N\sim_\Lambda
\diag(g_1,\ldots,g_k,
\varphi g_{k+1},\ldots,\varphi g_\ell).
\]
\end{lemma}
\begin{proof}
The case \(k=0\) is immediate.
Assume $k>0$, and let $B$ consist of the first
$k$ columns of $GU$.
Since $N(0)=(B,0)$, specialization gives
\[
I_i(B)=\langle g_1\cdots g_i\rangle S,
\qquad 1\le i\le k.
\]
Let $G_k=\diag(g_1,\ldots,g_k)$.
By Proposition~\ref{prop:coeff}, there exist
$P_1\in\GL_\ell(S)$ and $Q_1\in\GL_k(S)$ such that
$
P_1BQ_1=\begin{pmatrix}G_k\\0_{(\ell -k)\times k}\end{pmatrix}$.
Set $\widehat V=\diag(Q_1,I_{\ell-k})$ and
\begin{equation}\label{eq:uniformblocks}
M_0=P_1GU\widehat V
=\begin{pmatrix}G_k&C_1\\
0_{(\ell -k)\times k}&C_2\end{pmatrix},
\end{equation}
where $C_1\in S^{k\times(\ell-k)}$ and
$C_2\in S^{(\ell-k)\times(\ell-k)}$.
Since $\widehat V$ commutes with $E_k$, we have
\[
M_\varphi=P_1N\widehat V
=\begin{pmatrix}
G_k&\varphi C_1\\
0_{(\ell -k)\times k}&\varphi C_2
\end{pmatrix}.
\]

Let
$
C_1=(c_{ij}^{(1)})$, $
C_2=(c_{ij}^{(2)}).
$
For $1\le i\le k$ and $1\le j\le\ell-k$,
let $M_{ij}$ denote the submatrix of $M_0$
formed by the first $i$ rows and columns
$1,\ldots,i-1,k+j$.
Then
$
\det M_{ij}
=(g_1\cdots g_{i-1})c_{ij}^{(1)}.
$
Since $M_0\sim_S G$, we have
\[
I_i(M_0)=I_i(G)=\langle g_1\cdots g_i\rangle.
\]
Hence $g_i\mid c_{ij}^{(1)}$ for all $i,j$, and
$
G_k^{-1}C_1\in S^{k\times(\ell-k)}.
$
Define
\[
W_0=
\begin{pmatrix}
I_k&-G_k^{-1}C_1\\
0_{(\ell-k)\times k}&I_{\ell-k}
\end{pmatrix},
\qquad
W_\varphi=
\begin{pmatrix}
I_k&-\varphi G_k^{-1}C_1\\
0_{(\ell-k)\times k}&I_{\ell-k}
\end{pmatrix}.
\]
A direct computation yields
\[
M_0W_0=
\begin{pmatrix}
G_k&\\
&C_2
\end{pmatrix},
\qquad
M_\varphi W_\varphi=
\begin{pmatrix}
G_k&\\
&\varphi C_2
\end{pmatrix}.
\]

Since $M_0W_0\sim_S G$, for
$1\le i,j\le\ell-k$, let $M'_{ij}$
denote the submatrix of $M_0W_0$ formed
by rows $1,\ldots,k,k+i$ and columns
$1,\ldots,k,k+j$.
Then
$
\det M'_{ij}
=(g_1\cdots g_k)c_{ij}^{(2)}.
$
Since
\[
I_{k+1}(M_0W_0)
=I_{k+1}(G)
=\langle g_1\cdots g_{k+1}\rangle,
\]
we obtain
$
g_{k+1}\mid c_{ij}^{(2)}$ for $1\le i,j\le\ell-k$.
By Lemma~\ref{lem:blockideals}, we have
\[
\begin{aligned}
\langle g_1\cdots g_k\rangle I_j(C_2)
=I_{k+j}\!\left(
\begin{pmatrix}G_k&\\
&C_2\end{pmatrix}
\right)
=\langle g_1\cdots g_{k+j}\rangle,
\end{aligned}
\]
where $1\le j\le\ell-k$. Hence
\[
I_j(C_2)=\langle g_{k+1}\cdots g_{k+j}\rangle ,
\qquad 1\le j\le\ell-k.
\]
Let $\widehat G =\diag(g_{k+1},\ldots,g_\ell)$.
By Proposition~\ref{prop:coeff}, there exist
$P_2,Q_2\in\GL_{\ell-k}(S)$ such that
$
P_2C_2Q_2=\widehat G.
$
Set
\[
P=\diag(I_k,P_2)P_1,
\qquad
Q=\widehat V W_\varphi\diag(I_k,Q_2).
\]
Then $P,Q\in\GL_\ell(\Lambda)$, and
\[
\begin{aligned}
PNQ
=\begin{pmatrix}
G_k&\\
&\varphi P_2C_2Q_2
\end{pmatrix}
=\diag(g_1,\ldots,g_k,
\varphi g_{k+1},\ldots,\varphi g_\ell).
\end{aligned}
\]
%This proves the lemma.
\end{proof}

%During the subsequent reductions, some diagonal positions have already acquired their final powers of $T$. The next lemma shows how to leave these positions unchanged while increasing the powers in the remaining positions.

%The next lemma extends Lemma~\ref{lem:uniform} to diagonal factors with different powers of $\varphi$.

Next, we extend the above lemma to diagonal matrices whose entries already contain powers of $\varphi$.
\begin{lemma}\label{lem:raising}

Let $D=\diag(g_1\varphi^{r_1},\ldots,
g_k\varphi^{r_k},
g_{k+1}\varphi^s,\ldots,g_\ell\varphi^s)$ and $
W=DU\diag(I_k,\varphi I_{\ell-k}),
$
where $g_1,\dots, g_\ell$ are nonzero elements of
$K[x_1]_p$ satisfying $g_1\mid\cdots\mid g_\ell$,
$U\in\GL_\ell(S)$
 and
$0\le r_1\le\cdots\le r_k\le s$.
If
$
I_i(W)=
\langle (g_1\cdots g_i)\varphi^{r_1+\cdots+r_i}\rangle$ for $1\le i\le k,
$
then
\[
W\sim_\Lambda
\diag(g_1\varphi^{r_1},\ldots,
g_k\varphi^{r_k},
g_{k+1}\varphi^{s+1},\ldots,
g_\ell\varphi^{s+1}).
\]
\end{lemma}

\begin{proof}
If $r_1=\cdots=r_k=s$, the conclusion
follows directly from Lemma~\ref{lem:uniform}.

Suppose that $r_k<s$. Set
$
U=
\begin{pmatrix}
U_{11}&U_{12}\\
U_{21}&U_{22}
\end{pmatrix},
$
where  $U_{11}\in S^{k\times k}$. Then
\[
W=
\begin{pmatrix}
D_1U_{11}&\varphi D_1U_{12}\\
\varphi^sD_2U_{21}&\varphi^{s+1}D_2U_{22}
\end{pmatrix},
\]
where
$
D_1=\diag(g_1\varphi^{r_1},\ldots,
g_k\varphi^{r_k})$, 
$D_2=\diag(g_{k+1},\ldots,g_\ell).
$
If we set $\varphi=0$, then \(\det U_{11}\) is the only nonzero reduced $k$-minor of $W$.
Since $J_k(W)=\Lambda$, it follows that
$\det U_{11}\in S^\times$.
Right multiplication by
$\diag(U_{11}^{-1},I_{\ell-k})$ commutes with
$\diag(I_k,\varphi I_{\ell-k})$.
We may therefore assume that
\[
U=\begin{pmatrix}I_k&B\\C&E\end{pmatrix}.
\]
Since $U$ is unimodular, so is $V=E-CB$.
Let
$D_1=\diag(g_1\varphi^{r_1},\ldots,
g_k\varphi^{r_k})$ and
$D_2=\diag(g_{k+1},\ldots,g_\ell)$.
Then
\begin{equation}\label{eq:raisingblocks}
W=\begin{pmatrix}
D_1&\varphi D_1B\\
\varphi^sD_2C&\varphi^{s+1}D_2E
\end{pmatrix}.
\end{equation}
For $1\le i\le k$ and $1\le j\le\ell-k$,
subtract
$(g_{k+j}/g_i)\varphi^{s-r_i}C_{ji}$
times row $i$ from row $k+j$.
These coefficients belong to $\Lambda$, since
$g_i\mid g_{k+j}$ and $r_i\le s$.
Clearing the remaining off-diagonal block
by column operations and multiplying on the
right by $\diag(I_k,V^{-1})$
yields the required diagonal matrix.

Finally, suppose that
$r_1\le\cdots\le r_\tau<s
=r_{\tau+1}=\cdots=r_k$
for some $1\le\tau<k$.
Let $U_1\in S^{\tau\times k}$ be the submatrix
formed by the first $\tau$ rows and first
$k$ columns of $U$. By the preceding argument, we have
$I_\tau(U_1)=S$.
By Lemma~\ref{lem:completion}, there exists
$Q_0\in\mathrm{GL}_k(S)$ such that
$
U_1Q_0=(I_\tau,0).
$
Since $\diag(Q_0,I_{\ell-k})$ commutes with
$\diag(I_k,\varphi I_{\ell-k})$,
we may assume that
\[
U=
\begin{pmatrix}
I_\tau&0_{\tau \times (k-\tau)}&B_1\\
C_1&E_1&F_1
\end{pmatrix},
\]
where $B_1\in S^{\tau\times(\ell-k)}$,
$C_1\in S^{(\ell-\tau)\times\tau}$,
$E_1\in S^{(\ell-\tau)\times(k-\tau)}$,
and $F_1\in S^{(\ell-\tau)\times(\ell-k)}$.
Since $U$ is unimodular,
$V=(E_1,F_1-C_1B_1)$ is unimodular.
Set
$D_1=\diag(g_1\varphi^{r_1},\ldots,
g_\tau\varphi^{r_\tau})$ and
$D_2=\diag(g_{\tau+1},\ldots,g_\ell)$. Then
\[
W=
\begin{pmatrix}
D_1&0_{\tau \times (k-\tau)}&\varphi D_1B_1\\
\varphi^sD_2C_1&\varphi^sD_2E_1&
\varphi^{s+1}D_2F_1
\end{pmatrix}.
\]
By some elementary row and column operations, we obtain
\begin{equation}\label{eq:protectedblock}
W\sim_\Lambda \diag(D_1,\varphi^sN),
\end{equation}
where $N=D_2V\diag(I_{k-\tau},
\varphi I_{\ell-k})$. Every entry of $\varphi^sN$ is divisible
by $g_\tau\varphi^{r_\tau}$.
Thus, by Lemma~\ref{lem:blockideals},
\[
I_{\tau+j}(W)
=(\det D_1)\varphi^{sj}I_j(N).
\]
For $1\le j\le k-\tau$, the hypothesis gives
$
I_j(N)=\langle g_{\tau+1}\cdots g_{\tau+j}\rangle.
$
By Lemma~\ref{lem:uniform}, we have
\[
N\sim_\Lambda
\diag(g_{\tau+1},\ldots,g_k,
\varphi g_{k+1},\ldots,\varphi g_\ell).
\]
Consequently,
\[
\begin{aligned}
W\sim_\Lambda\diag(D_1,\varphi^sN)
\sim_\Lambda
\diag(g_1\varphi^{r_1},\ldots,
g_k\varphi^{r_k},
g_{k+1}\varphi^{s+1},\ldots,
g_\ell\varphi^{s+1}).
\end{aligned}
\]
\end{proof}

To carry out successive factor extraction, we need to control the rank and determinantal ideals of the remaining matrix factor.

%We next determine the rank of the remaining factor at $\varphi=0$.
\begin{lemma}\label{lem:rank}
Suppose that $M\in \Lambda ^{\ell\times\ell}$ has
invariant factors $g_i\varphi^{s_i}$, where
$g_1\mid\cdots\mid g_\ell$ are nonzero elements
of $K[x_1]_p$ and $0\le s_1\le\cdots\le s_\ell$.
Assume $J_i(M)=\Lambda $ for $1\le i\le\ell$.
Let $1\le k<\ell$ and $s_k\le h<s_{k+1}$.
If $H\in \Lambda ^{\ell\times\ell}$ satisfies
\[
M\sim_\Lambda 
\diag(g_1\varphi^{s_1},\ldots,
g_k\varphi^{s_k},
g_{k+1}\varphi^h,\ldots,g_\ell\varphi^h)H,
\]
then $I_i(H)=\Lambda $ for $1\le i\le k$ and
$
\rank_{\operatorname{Frac}(S)}H(0)=k.
$
In particular, $I_k(H(0))=S$.
\end{lemma}

\begin{proof}
Let
\[
D=\diag(g_1\varphi^{s_1},\ldots,
g_k\varphi^{s_k},
g_{k+1}\varphi^h,\ldots,g_\ell\varphi^h),
\]
so that $M\sim_\Lambda DH$, and set
$e_i=s_1+\cdots+s_i$ for $1\le i\le k$.
Since $J_i(M)=\Lambda$, we have
\[
I_i(DH)=\langle (g_1\cdots g_i)\varphi^{e_i}\rangle.
\]
Note that each \(i\times i\) minor of $DH$ is the product of the corresponding \(i\times i\) minor of $H$ and the diagonal entries of $D$ for its rows.
Since $g_1\mid\cdots\mid g_\ell$ and
$s_1\le\cdots\le s_k\le h$, the product of
these diagonal entries is divisible by
$(g_1\cdots g_i)\varphi^{e_i}$.
Hence every reduced $i$-minor of $DH$
belongs to $I_i(H)$. Consequently,
\[
\Lambda=J_i(DH)\subseteq I_i(H)\subseteq \Lambda,
\qquad 1\le i\le k.
\]
In particular, $I_k(H(0))=S$, so
$\rank_{\Frac(S)}H(0)\ge k$.

We now prove the reverse inequality.  By
\begin{equation}\label{eq:L36-dk}
d_k(DH)=(g_1\cdots g_k)\varphi^{e_k},
\end{equation}
there exists a $k\times k$ minor $\alpha$ of $DH$
such that $\varphi^{e_k+1}\nmid\alpha$.
Let $\mathcal I$ and $\mathcal J$ be the row
and column index sets defining $\alpha$.
Since $D$ is diagonal,
\[
\alpha=\left(\prod_{i\in\mathcal I}D_{ii}\right)
\det H_{\mathcal I,\mathcal J}.
\]
The fact that
$
\varphi^{e_k}\mid\prod_{i\in\mathcal I}D_{ii}$ and
$
\varphi^{e_k+1}\nmid\alpha
$ implies
the sum of the $\varphi$-exponents of
$D_{ii}$ for $i\in\mathcal I$ is exactly $e_k$,
and $\varphi\nmid\det H_{\mathcal I,\mathcal J}$.
Thus, letting $H_1$ consist of the rows
of $H$ indexed by $\mathcal I$, we obtain
$\rank_{\Frac(S)}H_1(0)=k$.

%Since the selected exponents sum to $e_k$,
%we have
Since $\sum_{i\in\mathcal I}\min\{s_i,h\}=e_k=\sum_{i=1}^k s_i$,
 the minimality of $e_k$ implies that
$
\{i\in\{1,\ldots,k\}:s_i<h\}
\subseteq\mathcal I.
$
So
\[
D_{ii}=g_i\varphi^h
\qquad (i\notin\mathcal I).
\]
Thus every row of $H$ outside $H_1$
corresponds to a diagonal entry of $D$
with $\varphi$-exponent $h$.
%If $s_k=h$, the selected rows must include
%all rows corresponding to diagonal entries
%of $D$ with $\varphi$-exponents less than $h$.
%Hence every row of $H$ outside $H_1$
%corresponds to a diagonal entry of $D$
%with $\varphi$-exponent $h$.
%
%If $s_k<h$, selecting any row after the first
%$k$ would make the sum of the exponents at least
%$e_k-s_k+h>e_k$, a contradiction.
%Thus $H_1$ consists of the first $k$ rows of $H$,
%and every remaining row also corresponds
%to a diagonal entry of $D$ with
%$\varphi$-exponent $h$.
Let $\mathbf h_j$ be any row
of $H$ outside $H_1$, and let
$H_j=\begin{pmatrix}H_1\\ \mathbf h_j\end{pmatrix}$.
Every $(k+1)$-minor of $DH$ formed from
these rows contains the diagonal factor
$\varphi^{e_k+h}$. On the other hand,
\begin{equation}\label{eq:L36-dk1}
d_{k+1}(DH)
=(g_1\cdots g_{k+1})
\varphi^{e_k+s_{k+1}}.
\end{equation}
Since the selected diagonal entries of $D$
have total $\varphi$-exponent $e_k$ and
each remaining entry has exponent $h<s_{k+1}$,
every $(k+1)$-minor of $H_j$ is divisible by
$\varphi^{s_{k+1}-h}$ and hence vanishes at
$\varphi=0$.
Thus $\rank_{\Frac(S)}H_j(0)=k$ for every
remaining row $\mathbf h_j$, which implies
$\rank_{\Frac(S)}H(0)=k$.
%This completes the proof.
\end{proof}

Now we are ready to present the Smith form equivalence criterion over $\Lambda$.

\begin{theorem}\label{thm:mixed}
Suppose that $M\in \Lambda^{\ell\times\ell}$ satisfies
$\det M=a\varphi^t$, where
$0\ne a\in K[x_1]_p$ and $t\ge0$.
Then $M\sim_\Lambda S_M$ if and only if
$J_i(M)=\Lambda$ for $1\le i\le\ell$.
\end{theorem}

\begin{proof}
Necessity follows from Lemma~\ref{lem:invariance}.
For sufficiency, the case $t=0$ follows from
Proposition~\ref{prop:coeff}.
Assume  $t>0$.
Let
\[
S_M=\diag(g_1\varphi^{s_1},\ldots,
g_\ell\varphi^{s_\ell})
\]
be the Smith form of $M$, where
$g_i\in K[x_1]_p$, $g_i\mid g_{i+1}$,
and $0\le s_1\le\cdots\le s_\ell$.

By Lemma~\ref{lem:splitting}, there exist
$G,H\in \Lambda^{\ell\times\ell}$ such that
$M=GH$, where the invariant factors of
$G$ and $H$ are $g_i$ and
$\varphi^{s_i}$, respectively.
By Proposition~\ref{prop:coeff}, there exist
$L_G,V_G\in\GL_\ell(\Lambda)$ such that
\[
L_GGV_G=\diag(g_1,\ldots,g_\ell).
\]
Let $P_0=L_G$ and $H_0=V_G^{-1}H$. Then
\[
P_0M=\diag(g_1,\ldots,g_\ell)H_0.
\]

For $0\le h\le s_\ell$, define
$
D_h=\diag(g_1\varphi^{\min(s_1,h)},\ldots,
g_\ell\varphi^{\min(s_\ell,h)}).
$
%We shall prove 
 We proceed by induction on $h$ that
there exist $P_h\in\GL_\ell(\Lambda)$ and
$H_h\in \Lambda^{\ell\times\ell}$ satisfying
\begin{equation}\label{eq:iteration}
P_hM=D_hH_h.
\end{equation}
The preceding construction establishes
\eqref{eq:iteration} for $h=0$.
Assume that \eqref{eq:iteration} holds for
some $0\le h<s_\ell$. We distinguish
the following two cases.

\emph{Case 1. $h<s_1$.}

In this case,
\[
D_h=\varphi^h\diag(g_1,\ldots,g_\ell).
\]
Since $d_1(M)=g_1\varphi^{s_1}$,
every entry of $P_hM$ is divisible by
$\varphi^{h+1}$. As
\[
P_hM=D_hH_h
=\varphi^h\diag(g_1,\ldots,g_\ell)H_h
\]
and none of the $g_i$ is divisible by
$\varphi$, every entry of $H_h$ is
divisible by $\varphi$.
Hence $H_h=\varphi H_{h+1}$ for some
$H_{h+1}\in \Lambda^{\ell\times\ell}$.
Taking $P_{h+1}=P_h$ and noting that
$D_{h+1}=\varphi D_h$, we obtain
\[
P_{h+1}M=D_{h+1}H_{h+1}.
\]

\emph{Case 2. $s_k\le h<s_{k+1}$ for some
$1\le k<\ell$.}

In this case,
\[
D_h=\diag(g_1\varphi^{s_1},\ldots,
g_k\varphi^{s_k},
g_{k+1}\varphi^h,\ldots,
g_\ell\varphi^h).
\]
By Lemma~\ref{lem:rank}, we have
\[
\rank_{\operatorname{Frac}(S)}H_h(0)=k,
\qquad I_k(H_h(0))=S.
\]
Lemma~\ref{lem:completion} gives
$L_h\in\GL_\ell(S)$ such that the last
$\ell-k$ rows of $L_hH_h(0)$ are zero.
Hence the corresponding rows of
$L_hH_h$ are divisible by $\varphi$,
and there exists $H'_h\in \Lambda^{\ell\times\ell}$
such that
\begin{equation}\label{eq:mixed-row-division}
L_hH_h=E_kH'_h,
\qquad
E_k=\diag(I_k,\varphi I_{\ell-k}).
\end{equation}
Let $U_h=L_h^{-1}\in\GL_\ell(S)$ and
\begin{equation}\label{eq:mixed-step-matrix}
W_h=D_hU_hE_k.
\end{equation}
Then
$
P_hM=W_hH'_h.
$
For $1\le i\le k$, let
$\delta_i=(g_1\cdots g_i)
\varphi^{s_1+\cdots+s_i}$.
Since $P_h$ is unimodular, the
Cauchy-Binet formula gives
\[
I_i(M)=I_i(P_hM)\subseteq I_i(W_h).
\]
On the other hand, every $i\times i$
minor of $W_h$ is divisible by $\delta_i$,
because $W_h=D_hU_hE_k$ and
$g_1\mid\cdots\mid g_\ell$.
Consequently,
\begin{equation}\label{eq:sandwich}
\langle \delta_i\rangle =I_i(M)
\subseteq I_i(W_h)
\subseteq\langle \delta_i\rangle,
\qquad 1\le i\le k.
\end{equation}
By Lemma~\ref{lem:raising}, there exist
$A_h,B_h\in\GL_\ell(\Lambda)$ such that
$A_hW_hB_h=D_{h+1}$.
Set $
P_{h+1}=A_hP_h$ and
$H_{h+1}=B_h^{-1}H'_h$.
Then
\[
P_{h+1}M=D_{h+1}H_{h+1}.
\]
 After $s_\ell$
steps, we obtain
\[
P_{s_\ell}M=D_{s_\ell}H_{s_\ell}
=S_MH_{s_\ell}.
\]
Since $\det S_M=\det M\ne0$, $H_{s_\ell}$ is unimodular.
Therefore, $M\sim_\Lambda S_M$.
%This completes the proof.
\end{proof}

%\subsection{Answer to Problem~1.1 in the bivariate case}
\subsection{ Smith form equivalence in the bivariate case}
\label{subsec:bivariate}
%We return to the factor $\varphi=py+q$ with $p,q\in K[x]$. Theorem~\ref{thm:mixed} provides a Smith reduction after $p$ has been inverted. To return to $K[x,y]$, we shall work modulo the determinant and lift the required matrix transformations. Before doing so, we separate the factors of $f$ that would otherwise disappear upon inversion of $p$.
%In this subsection, we use Theorem~\ref{thm:mixed} and an elementary
%lifting argument to establish a Smith-equivalence
%criterion for bivariate polynomial matrices
%over $R_0$ with determinants of the form
%$f\varphi^t$. We first establish several key lemmas.

In this subsection, we lift the localized equivalence given in Theorem~\ref{thm:mixed} to the bivariate polynomial ring $R_0$ using the Chinese remainder theorem and elementary matrix lifting. We begin with several auxiliary lemmas.

%For the rest of this subsection, let $R_0=K[x_1,x_n]$.

%For a matrix $U$, let $\overline{U}$ denote its entrywise reduction modulo the specified ideal.
%An ideal $J$ is nilpotent if $J^N=0$ for some positive integer $N$.

%For the rest of this subsection, put $R_0=K[x,y]$. A multiplier over $(R_0)_p$ may contain denominators that cannot be removed entrywise. We instead reduce it modulo a suitable part of the determinant, where $p$ is a unit, and express the resulting determinant-one matrix as a product of elementary matrices. The coefficients in that product can then be lifted to $R_0$. The next results justify this procedure in the matrix size already given, including size two.

%For a commutative ring $R$, let $\SL_\ell(R)$ be the group of matrices of order $\ell$ with determinant $1$. An elementary matrix is $E_{ij}(c)=I_\ell+ce_{ij}$, where $i\ne j$ and $e_{ij}$ has a single $1$ in position $(i,j)$ and zeros elsewhere. Left multiplication adds $c$ times row $j$ to row $i$; right multiplication adds $c$ times column $i$ to column $j$. The subgroup generated by these matrices is denoted by $E_\ell(R)$. Under a surjective ring homomorphism, each elementary matrix lifts by choosing a preimage of its coefficient. A bar on an element or matrix denotes its image in the specified quotient. Matrix congruences are understood entrywise. An ideal $J$ is nilpotent if $J^N=0$ for a positive integer $N$.

\begin{lemma}\label{lem:nilpotent}
Let $J$ be a nilpotent ideal of a commutative ring $\mathcal{R}$,
and let $\ell\ge2$. If
$\SL_\ell(\mathcal{R}/J)=E_\ell(\mathcal{R}/J)$, then
$\SL_\ell(\mathcal{R})=E_\ell(\mathcal{R})$.
\end{lemma}
\begin{proof}
%Let $U\In\Mathrm{Sl}_\Ell(\Mathcal{R})$.
%Lift An Elementary Factorization Of $\Overline U\In \Sl_\Ell(\Mathcal{R}/J)$ To
%$V\In E_\Ell(\Mathcal{R})$. Then $Uv^{-1}\Equiv I_\Ell\Pmod J$. 
Let $U\in\SL_\ell(\mathcal{R})$ and let $\overline U$ denote its image in $\SL_\ell(\mathcal{R}/J)$.
 Lifting an elementary factorization of $\overline U$ to $\mathcal{R}$ yields $V\in E_\ell(\mathcal{R})$ such that $U\equiv V\pmod J$.
Since $J$ is nilpotent, choose an integer $e\ge1$ such that $J^e=0$.
For $c\in J$, the element $1+c$ is a unit, with inverse
$1-c+\cdots+(-c)^{e-1}$.
Set $W=UV^{-1}$ and write
$
W=\begin{pmatrix}
u&a\\
b&C
\end{pmatrix}.
$
Since $W\equiv I_{\ell}\pmod J$, we have $u\in1+J$,
$C\equiv I_{\ell-1}\pmod J$, and every entry of $a$ and $b$
belongs to $J$. In particular, $u$ is a unit. By some elementary
operations, we have
$$
W\sim_\mathcal{R}
\begin{pmatrix}
u&0_{1 \times (\ell -1)}\\
0_{(\ell -1) \times 1 }&C-bu^{-1}a
\end{pmatrix}.
$$
Every entry of $bu^{-1}a$ belongs to $J^2\subseteq J$.
Thus the remaining block is again congruent to the identity
modulo $J$, and its first diagonal entry is again a unit.
Repeating this elimination on the successive remaining blocks gives
$
PWQ=D=\operatorname{diag}(u_1,\ldots,u_{\ell})$, where
$P,Q\in E_{\ell}(\mathcal{R})$, $u_i\in \mathcal{R}^{\times}$ and 
$u_1\cdots u_{\ell}=\det D=\det W=1$.

Such a diagonal matrix is a product of matrices having
$\operatorname{diag}(u,u^{-1})$ in two coordinate positions
and the identity elsewhere. For every unit $u$, we have
\begin{equation}\label{eq:unitpair}
 \diag(u,u^{-1})=
 E_{12}(u)E_{21}(-u^{-1})E_{12}(u)
 E_{12}(-1)E_{21}(1)E_{12}(-1).
\end{equation}
Formula~\eqref{eq:unitpair}
shows that $D\in E_\ell(\mathcal{R})$.
Hence $W\in E_\ell(\mathcal{R})$ and
$U=WV\in E_\ell(\mathcal{R})$.
\end{proof}

We next apply Lemma~\ref{lem:nilpotent} to the following quotient rings.

\begin{lemma}\label{lem:treequotient}
Let $0\ne a\in K[x_1]_p$ and $t\ge0$.
If $a\varphi^t$ is a nonunit in $(R_0)_p$, then
$
\SL_\ell((R_0)_p/\langle a\varphi^t\rangle)
=E_\ell((R_0)_p/\langle a\varphi^t\rangle)
$
for every $\ell\ge2$.
Moreover, for every nonzero nonunit $g\in K[x_1]$,
$
\SL_\ell((K[x_1]/\langle g\rangle)[x_n])
=E_\ell((K[x_1]/\langle g\rangle)[x_n])
$
for all $\ell\ge2$.
\end{lemma}

\begin{proof}
Let $T=K[x_1]_p$. Since $p$ is invertible
in $T$ and $x_n=(\varphi-q)/p$, we have
\[
(R_0)_p=T[\varphi].
\]
Moreover, since $T=K[x_1]_p$ is a localization
of the Euclidean domain $K[x_1]$, elementary
row reduction gives
$
\SL_\ell(T)=E_\ell(T)
$
for  all $\ell\ge2$.

First, suppose that $t=0$. Let $\rho$ be
the product of the distinct irreducible
factors of $a$ in $T$. Consider
\[
C=T[\varphi]/\langle a\rangle,
\qquad
J=\langle\rho\rangle/\langle a\rangle.
\]
Since $a$ divides a sufficiently high
power of $\rho$, the ideal $J$ is nilpotent.
By the Chinese remainder theorem, we have
\[
T/\langle\rho\rangle
\cong\prod_{i=1}^sT/\langle\pi_i\rangle,
\]
where $\pi_1,\ldots,\pi_s$ are the
distinct irreducible factors of $a$ in $T$.
Consequently,
\[
C/J
\cong T[\varphi]/\langle\rho\rangle
\cong
(T/\langle\rho\rangle)[\varphi]
\cong
\prod_{i=1}^s
(T/\langle\pi_i\rangle)[\varphi].
\]
Each $T/\langle\pi_i\rangle$ is a field,
so Euclidean reduction gives
$\SL_\ell(C/J)=E_\ell(C/J)$.

By Lemma~3.10,
\[
\SL_\ell(C)=E_\ell(C).
\]
%The same argument with $K[x_1]$ in place
%of $T$ and $x_n$ in place of $\varphi$
%proves the second assertion.
Replacing $T$ and $\varphi$ by $K[x_1]$ and $x_n$, respectively, the same argument proves the second assertion.

Next, suppose that $a$ is a unit and $t>0$.
Then
\[
T[\varphi]/\langle a\varphi^t\rangle
\cong T[\varphi]/\langle\varphi^t\rangle.
\]
In $T[\varphi]/\langle\varphi^t\rangle$,
the ideal
$
J=\langle\varphi\rangle/\langle\varphi^t\rangle
$
satisfies $J^t=0$. Moreover,
\[
\bigl(T[\varphi]/\langle\varphi^t\rangle\bigr)/J
\cong T[\varphi]/\langle\varphi\rangle
\cong T.
\]
 Since
$\SL_\ell(T)=E_\ell(T)$, Lemma~3.10
gives the conclusion.

Finally, suppose that $a$ is a nonunit
and $t>0$. Let $\rho$ be as above.
The ideal
\[
\langle\rho\varphi\rangle/
\langle a\varphi^t\rangle
\]
is nilpotent in
$T[\varphi]/\langle a\varphi^t\rangle$.
Thus, by Lemma~3.10, it suffices to prove
$\SL_\ell(B)=E_\ell(B)$ for
\[
B=T[\varphi]/\langle\rho\varphi\rangle.
\]
Since $\langle\rho\varphi\rangle
\subseteq\langle\rho\rangle$ and \(\langle\rho\rangle B=\langle\rho\rangle/\langle\rho\varphi\rangle\), we have
\[
B/\langle\rho\rangle B
\cong T[\varphi]/\langle\rho\rangle
\cong (T/\langle\rho\rangle)[\varphi].
\]
Therefore, the first case gives
$
\SL_\ell(B/\langle\rho\rangle B)
=E_\ell(B/\langle\rho\rangle B).
$
Let $U\in\SL_\ell(B)$. Lifting an elementary
factorization of its image modulo $\rho$
gives $V\in E_\ell(B)$ such that
\[
UV^{-1}\equiv I_\ell
\pmod{\langle\rho\rangle B}.
\]
Hence
\[
UV^{-1}=I_\ell+\rho N(\varphi)
       =I_\ell+\rho N(0)
\]
for some $N(\varphi)\in T[\varphi]^{\ell\times\ell}$,
where the second equality follows from
$\rho\varphi=0$ in $B$.
Evaluating $UV^{-1}\in\SL_\ell(B)$
at $\varphi=0$ gives
\[
W_0=I_\ell+\rho N(0)\in\SL_\ell(T).
\]
Since $\SL_\ell(T)=E_\ell(T)$,
we obtain $UV^{-1}\in E_\ell(B)$,
and hence $U\in E_\ell(B)$.
Therefore $\SL_\ell(B)=E_\ell(B)$,
and Lemma~3.10 completes the proof.
\end{proof}

Combining Lemmas~\ref{lem:support} and \ref{lem:treequotient}, we obtain the following result.
%We can now treat the whole bivariate determinant. %The comaximal decomposition used here is the one from Lemma~\ref{lem:support}, not a separation of the univariate factor from the power of $\varphi$.

\begin{corollary}\label{cor:detquotient}
Let $R_0=K[x_1,x_n]$, let $\varphi=px_n+q$ with $p,q\in K[x_1]$, $p\ne0$, and $\gcd(p,q)=1$, and let $d=f\varphi^t$ be a nonzero nonunit, where $0\ne f\in K[x_1]$ and $t\ge0$. Then 
$\SL_\ell(R_0/\langle d\rangle)
=E_\ell(R_0/\langle d\rangle)$
 for every $\ell\ge2$.
\end{corollary}
\begin{proof}
If $t=0$, the conclusion follows from the last
assertion of Lemma~\ref{lem:treequotient}.
Assume $t>0$, and write $f=gh$ as in
Lemma~\ref{lem:support}. Let $b=h\varphi^t$,
so that $d=gb$. By Lemma~\ref{lem:support},
we have
\[
\langle g,b\rangle
=\langle p,b\rangle=R_0.
\]
Since $p$ is invertible modulo $b$, we have
\[
R_0/\langle b\rangle
\cong (R_0)_p/\langle b\rangle
= K[x_1]_p[\varphi]/
\langle h\varphi^t\rangle.
\]
By Lemma~\ref{lem:treequotient},
$
\SL_\ell(R_0/\langle b\rangle)
=E_\ell(R_0/\langle b\rangle).
$
If $g$ is a unit, then
$\langle d\rangle=\langle b\rangle$,
and the conclusion follows.
Suppose that $g$ is a nonunit.
Since
\[
R_0/\langle g\rangle
\cong (K[x_1]/\langle g\rangle)[x_n],
\]
the last assertion of
Lemma~\ref{lem:treequotient} gives
$
\SL_\ell(R_0/\langle g\rangle)
=E_\ell(R_0/\langle g\rangle).
$
The Chinese remainder theorem yields
\[
R_0/\langle d\rangle
\cong R_0/\langle g\rangle
\times R_0/\langle b\rangle.
\]
Hence
$
\SL_\ell(R_0/\langle d\rangle)
=E_\ell(R_0/\langle d\rangle).
$
\end{proof}

 Next, two lemmas are established to lift matrix equivalence via the preceding corollary.
%The following lemma converts a congruence modulo the determinant into an exact equivalence when the determinants are equal.
\begin{lemma}\label{lem:detcorrection}
Let $R'$ be a domain,  $D=\diag(\sigma_1,\ldots,\sigma_\ell)\in R'^{\ell\times\ell}$ with all \(\sigma_i\neq 0\), and $d=\det D$. If $F=D+dC$ for matrices $F,C\in R'^{\ell\times\ell}$ and $\det F=d$, then $F=DH$ for some $H\in\SL_\ell(R')$.
\end{lemma}
\begin{proof}
Let
$H=I_\ell+\operatorname{diag}(d/\sigma_1,\ldots,d/\sigma_\ell)C$.
Since $\sigma_i\mid d$, the entries of $H$ belong to $R'$,
and $DH=D+dC=F$.
Taking determinants gives $d\det H=d$.
As $R'$ is a domain and $d\ne0$, we obtain $\det H=1$.
\end{proof}

%Lemma~\ref{lem:detcorrection} gives the following lifting result.

\begin{lemma}\label{lem:quotientdescent}
Let $R'$ be a domain and $F\in R'^{\ell\times\ell}$, where $\ell\ge2$. Let $S_F$ be a diagonal matrix over $R'$
with $\det F=\det S_F=d\ne0$. 
Suppose that
$\SL_\ell(R'/\langle d\rangle)
=E_\ell(R'/\langle d\rangle)$
and that
$\widetilde P\,\widetilde F\,\widetilde Q
=\widetilde {S_F}$
for some
$\widetilde P, \widetilde Q
\in\SL_\ell(R'/\langle d\rangle)$, where $\widetilde F$ and $\widetilde{S_F}$
are the images of $F$ and $S_F$
over $R'/\langle d\rangle$.
Then $F\sim_{R'}S_F$.
\end{lemma}
\begin{proof}
Factor $\widetilde P$ and $\widetilde Q$ into elementary
matrices over $R'/\langle d\rangle$, and lift their coefficients to $R'$.
This gives $P,Q\in E_\ell(R')$ with the prescribed reductions.
Hence $PFQ=S_F+dC$ for some $C\in R'^{\ell\times\ell}$.
Since $\det P=\det Q=1$, we have $\det(PFQ)=d$.
By Lemma~\ref{lem:detcorrection}, $PFQ=S_FH$ for some $H\in\mathrm{SL}_\ell(R')$. Therefore $PF(QH^{-1})=S_F$.
\end{proof}
%\begin{proof}
%The elementary-generation hypothesis permits us to factor $\overline P$ and $\overline Q$ into elementary matrices. Choose representatives in $R$ of their coefficients, obtaining $P,Q\in E_\ell(R)$. Their reductions are the prescribed quotient multipliers, so $PFQ=S+dC$ for a matrix $C$ over $R$. Since $P$ and $Q$ have determinant $1$, the left-hand side has determinant $d$. Lemma~\ref{lem:detcorrection} gives $PFQ=SH$ with $H\in\SL_\ell(R)$. Hence $PF(QH^{-1})=S$, with both multipliers over $R$.
%\end{proof}

%The bivariate proof now combines the localized reduction with this lifting statement. The normalization of the localized determinants is included explicitly, because it is determinant-one matrices that can be lifted by the preceding lemmas.
%We now obtain the bivariate Smith-equivalence criterion.
The following theorem settles Problem~\ref{pro1} affirmatively in the bivariate case for nonsingular square matrices.

\begin{theorem}\label{thm:bivariate}
Let $F\in R_0^{\ell\times\ell}$ and $\det F=f(x_1)(p(x_1)x_n+q(x_1))^t$, where $f,p\in K[x_1]\setminus\{0\}$, $q\in K[x_1]$, $\gcd(p,q)=1$, and $t\ge0$. Then $F\sim_{R_0}S_F$ if and only if $J_i(F)=R_0$ for $1\le i\le\ell$.
\end{theorem}

\begin{proof}
Necessity follows from Lemma~\ref{lem:invariance}.
For sufficiency, the case $t=0$ follows from Lemma~\ref{thm:univariate}.
Assume that  $t>0$.
Let $d=\det F$, and let $S_F=\diag(\sigma_1,\ldots,\sigma_\ell)$
be the Smith form of $F$, where
$\sigma_1\mid\cdots\mid\sigma_\ell$ and
$\sigma_1\cdots\sigma_\ell=d$.

After inverting $p$, the relation
$x_n=(\varphi-q)/p$ gives
$(R_0)_p=K[x_1]_p[\varphi]$. Regard $F$ as a matrix over \((R_0)_p\).
By Theorem~\ref{thm:mixed}, there exist
$U,V\in\GL_\ell((R_0)_p)$ such that
\[
UFV=S_F.
\]

Next, write $f=gh$ as in Lemma~\ref{lem:support}
and let $b=h\varphi^t$, so that $d=gb$.
By the argument of Lemma~\ref{lem:splitting}
applied over $R_0$, we obtain
$F=GH$, where
$
\det G=g$, $\det H=b$
and $J_i(G)=J_i(H)=R_0$ for $1\le i\le\ell$.
Choose the invariant factors $\alpha_i$ of $G$
and $\beta_i$ of $H$ so that
$\alpha_i\beta_i=\sigma_i$.
Let
\[
D_\alpha=\diag(\alpha_1,\ldots,\alpha_\ell),
\qquad
D_\beta=\diag(\beta_1,\ldots,\beta_\ell),
\]
so that $D_\alpha D_\beta=S_F$.
By Lemma~\ref{thm:univariate}, there exist
$L,W\in\GL_\ell(R_0)$ satisfying
\[
LGW=D_\alpha.
\]
Over $(R_0)_b$, both $H$ and $D_\beta$
are invertible. Thus, taking
$P=L$ and $Q=H^{-1}WD_\beta$, we obtain
\[
PFQ=LGWD_\beta=S_F.
\]
Taking determinants in $UFV=S_F$
and $PFQ=S_F$ gives
$
\det U\det V=\det P\det Q=1.
$
We may assume that
\[
U,V\in\SL_\ell((R_0)_p),
\qquad
P,Q\in\SL_\ell((R_0)_b).
\]

By Lemma~\ref{lem:support}, we have
\[
\langle p,b\rangle
=\langle g,b\rangle=R_0.
\]
In the following quotient reductions,
$\widetilde F$ and $\widetilde{S_F}$
denote the images of $F$ and $S_F$
in the respective quotient rings.
Since $\langle p,b\rangle=R_0$, the image of $p$
is a unit in $R_0/\langle b\rangle$.
Hence the quotient map extends to a homomorphism
\[
\rho_b:(R_0)_p\longrightarrow
R_0/\langle b\rangle.
\]
Applying $\rho_b$ to $UFV=S_F$ gives
\[
\rho_b(U)\widetilde F\rho_b(V)
=\widetilde{S_F}
\]
over $R_0/\langle b\rangle$, where
$\rho_b(U),\rho_b(V)\in
\SL_\ell(R_0/\langle b\rangle)$.

We now use the factorization $d=gb$ to obtain
an equivalence modulo $d$.
If $g$ is a unit, then
$\langle d\rangle=\langle b\rangle$,
so the reduction modulo $b$ already gives
the required equivalence modulo $d$.

Suppose that $g$ is a nonunit.
Since $\langle g,b\rangle=R_0$, the image of $b$
is a unit in $R_0/\langle g\rangle$.
Hence the quotient map extends to a homomorphism
\[
\rho_g:(R_0)_b\longrightarrow
R_0/\langle g\rangle.
\]
Applying $\rho_g$ to $PFQ=S_F$ gives
\[
\rho_g(P)\widetilde F\rho_g(Q)
=\widetilde{S_F}
\]
over $R_0/\langle g\rangle$, where
$\rho_g(P),\rho_g(Q)\in
\SL_\ell(R_0/\langle g\rangle)$.

We now combine the reductions modulo $g$ and $b$. By the Chinese remainder theorem,
\[
R_0/\langle d\rangle
\cong R_0/\langle g\rangle
\times R_0/\langle b\rangle.
\]
It follows that
$
\SL_\ell(R_0/\langle d\rangle)
\cong
\SL_\ell(R_0/\langle g\rangle)
\times
\SL_\ell(R_0/\langle b\rangle).
$
Consequently, there exist
$\widetilde P,\widetilde Q\in
\SL_\ell(R_0/\langle d\rangle)$
such that their images modulo $g$ are
$\rho_g(P),\rho_g(Q)$, respectively,
and their images modulo $b$ are
$\rho_b(U),\rho_b(V)$, respectively. The two quotient reductions give
\[
\widetilde P\,\widetilde F\,\widetilde Q
=\widetilde{S_F}
\]
over $R_0/\langle d\rangle$.
Thus, in either case, $F$ and $S_F$
are equivalent over $R_0/\langle d\rangle$
by matrices in $\SL_\ell(R_0/\langle d\rangle)$.
By Corollary~\ref{cor:detquotient}, we have
\[
\SL_\ell(R_0/\langle d\rangle)
=E_\ell(R_0/\langle d\rangle).
\]
Hence Lemma~\ref{lem:quotientdescent} applies
and yields $F\sim_{R_0}S_F$.
\end{proof}

\subsection{Reduction of the multivariate case to the bivariate case}\label{subsec:multivariate}
We now apply the local-global principle
to eliminate the additional variables
$x_2,\ldots,x_{n-1}$ through successive
equivalence transformations. 
The desired Smith form equivalence then follows from the bivariate result given in Section \ref{subsec:bivariate}.
%This reduces the multivariate problem
%to the bivariate case established above.

%We next prove the multivariate case by specializing the additional variables successively through equivalence transformations.
\begin{lemma}\label{lem:nonmonicdescent}
Let $H\in R^{\ell\times\ell}$ and $\det H =h\varphi^t$, where $0\ne h\in K[x_1]$, $\gcd(h,p)=1$, and $t\ge0$. If $J_i(H)=R$ for $1\le i\le\ell$, then  $H\sim_{R}H(x_1,0,\ldots,0,x_n)$.
\end{lemma}

\begin{proof}
The case $n=2$ is immediate. Assume $n>2$.
Fix $j$ with $2\le j\le n-1$, and let
$\widehat{R}=K[x_1,\ldots,x_{j-1},x_{j+1},\ldots,x_n]$,
so that $R=\widehat{R}[x_j]$.
Regard $H$ as a matrix $H(x_j)$ over $\widehat{R}[x_j]$,
and let $H(0)$ denote evaluation at $x_j=0$.
Let $b=h(x_1)\varphi^t\in \widehat{R}$.

After inverting $p$, Theorem~\ref{thm:mixed}
gives $P(x_j),Q(x_j)\in\GL_\ell(\widehat{R}_p[x_j])$
such that
$
P(x_j)H(x_j)Q(x_j)=D,
$
where $D$ is the Smith form independent of $x_j$. Specialization at $x_j=0$ gives
\[
P(0)H(0)Q(0)=D.
\]
Since $P(0)$ and $Q(0)$ remain unimodular,
we obtain
\begin{equation}\label{eq:nonmonic-local}
P(0)^{-1}P(x_j)H(x_j)Q(x_j)Q(0)^{-1}
=H(0).
\end{equation}
Over $\widehat{R}_b[x_j]$, both $H(x_j)$ and $H(0)$
are invertible, since their determinants
equal $b$. Hence
\begin{equation}\label{eq:nonmonic-invertible-local}
H(0)H(x_j)^{-1}H(x_j)=H(0).
\end{equation}

By Lemma~\ref{lem:support}, we have
$\langle p,b\rangle=\widehat{R}$.
Let $\mathfrak m$ be any maximal ideal of $\widehat{R}$.
If $p\notin\mathfrak m$, the equivalence in
\eqref{eq:nonmonic-local} holds over
$\widehat{R}_{\mathfrak m}[x_j]$.
If $p\in\mathfrak m$, then $b\notin\mathfrak m$,
and \eqref{eq:nonmonic-invertible-local}
gives the equivalence over the same ring.
Thus $H(x_j)\sim_{\widehat{R}_{\mathfrak m}[x_j]} H(0)$ for every maximal ideal
$\mathfrak m$ of $\widehat{R}$.
By Lemma~\ref{thm:localglobal}, we obtain
\[
H(x_j)\sim_{\widehat{R}[x_j]}H(0).
\]

Moreover, since $J_i(H)=R$, we have
$I_i(H)=\langle d_i(H)\rangle$, where
$d_i(H)$ can be chosen in $K[x_1,x_n]$.
Specialization at $x_j=0$ therefore gives
\[
I_i(H(0))=\langle d_i(H)\rangle\ \text{for }1\le i\le\ell.
\]
Consequently, $H(0)$ has the same
determinantal divisors up to units and
$J_i(H(0))=\widehat{R}$ for $1\le i\le\ell$.
Repeating this argument for the remaining
additional variables yields
$
H\sim_R H(x_1,0,\ldots,0,x_n).
$
\end{proof}

 Now we are  ready to present our main theorem.

\begin{theorem}\label{thm:main}
Let $F\in R^{\ell\times m}$ have rank $r>0$
and suppose that $d_r(F)=f\varphi^t$,
where $0\ne f\in K[x_1]$ and $t\ge0$.
Then $F\sim_R S_F$ if and only if
$J_i(F)=R$ for $1\le i\le r$.
\end{theorem}

\begin{proof}
Necessity follows from Lemma~\ref{lem:invariance}.
For sufficiency, first assume that $F$ is square and $\det F=f\varphi^t$.
The case \(n=2\) follows from Theorem~\ref{thm:bivariate}. Assume now \(n>2\).
The case $t=0$ follows
from Lemma~\ref{thm:univariate}, so we only need to consider $t>0$.

Write $f=gh$ as in Lemma~\ref{lem:support},
and let $b=h\varphi^t$.
By the argument of Lemma~\ref{lem:splitting}
applied over $R$, we obtain $F=GH$, where $\det G=g$, $\det H=b$ and
 $J_i(G)=J_i(H)=R$ for $1\le i\le\ell$.
Fix $j$ with $2\le j\le n-1$, and let
\[
\widehat{R}=K[x_1,\ldots,x_{j-1},x_{j+1},\ldots,x_n],
\qquad R=\widehat{R}[x_j].
\]
Regard $F,G,H$ as matrices in $x_j$,
and denote specialization at $x_j=0$ by
$F(0),G(0),H(0)$, respectively.
Since $\det G=g\in K[x_1]\setminus\{0\}$,
Lemma~\ref{thm:univariate} gives
$P,Q\in\GL_\ell(\widehat{R}[x_j])$ such that
\[
P(x_j)G(x_j)Q(x_j)
=D=P(0)G(0)Q(0),
\]
where $D$ is diagonal with entries in $K[x_1]$.
As $P(0),Q(0)\in\GL_\ell(\widehat{R})$, the matrices
\[
U_G=P(0)^{-1}P(x_j),\qquad
V_G=Q(x_j)Q(0)^{-1}
\]
are unimodular over $\widehat{R}[x_j]$ and satisfy
$
U_GG(x_j)V_G=G(0).
$
Since $\gcd(h,p)=1$,
Lemma~\ref{lem:nonmonicdescent} likewise
gives $U_H,V_H\in\GL_\ell(\widehat{R}[x_j])$
such that
$
U_HH(x_j)V_H=H(0).
$
By Lemma~\ref{lem:support}, we have
$\langle g,b\rangle=\widehat{R}$.
Let $\mathfrak m$ be an arbitrary maximal ideal of $\widehat{R}$.
Then at least one of $g$ and $b$ lies outside
$\mathfrak m$.

If $g\notin\mathfrak m$, then $g$ is a unit
in $\widehat{R}_{\mathfrak m}$.
Since $\det G(x_j)=\det G(0)=g$, both $G(x_j)$ and $G(0)$ are invertible over
$\widehat{R}_{\mathfrak m}[x_j]$.
Using $U_HH(x_j)V_H=H(0)$, we obtain
\begin{equation}\label{eq:main-local-g}
\begin{aligned}
\bigl(G(0)U_HG(x_j)^{-1}\bigr)
F(x_j)V_H
=G(0)U_HH(x_j)V_H
=G(0)H(0)=F(0).
\end{aligned}
\end{equation}
Both multipliers in \eqref{eq:main-local-g}
are unimodular over $\widehat{R}_{\mathfrak m}[x_j]$,
so $F(x_j)\sim_{\widehat{R}_{\mathfrak m}[x_j]} F(0)$.

If $b\notin\mathfrak m$, then $b$ is a unit
in $\widehat{R}_{\mathfrak m}$.
Similarly, $H(x_j)$ and $H(0)$ are
invertible over $\widehat{R}_{\mathfrak m}[x_j]$.
Using $U_GG(x_j)V_G=G(0)$, we obtain
\begin{equation}\label{eq:main-local-b}
\begin{aligned}
U_GF(x_j)
\bigl(H(x_j)^{-1}V_GH(0)\bigr)
=U_GG(x_j)V_GH(0)
=G(0)H(0)=F(0).
\end{aligned}
\end{equation}
Again, both multipliers in
\eqref{eq:main-local-b} are unimodular
over $\widehat{R}_{\mathfrak m}[x_j]$.
Therefore,
$
F(x_j)\sim_{\widehat{R}_{\mathfrak m}[x_j]}F(0)
$.
By Lemma~\ref{thm:localglobal}, we obtain
\[
F(x_j)\sim_{\widehat{R}[x_j]}F(0).
\]

Apply this argument successively to
$x_{n-1},x_{n-2},\ldots,x_2$.
Since the determinantal divisors belong
to $K[x_1,x_n]$, the ideal equalities
$
I_i(F)=\langle d_i(F)\rangle
$
are preserved under these specializations.
Hence
\begin{equation}\label{eq:allspecialized}
F\sim_R\widehat F,\qquad
\widehat F=F(x_1,0,\ldots,0,x_n)
\in R_0^{\ell\times\ell}.
\end{equation}
Moreover, $\det\widehat F=f\varphi^t$
and $J_i(\widehat F)=R_0$
for $1\le i\le\ell$.
By Theorem~\ref{thm:bivariate},
$\widehat F\sim_{R_0}S_F$,
which proves the square case.

Finally, let $F\in R^{\ell\times m}$ have
arbitrary dimensions and rank $r>0$.
By the argument of Lemma~\ref{lem:squareblock}
applied over $R$, there exist
$P\in\GL_\ell(R)$ and $Q\in\GL_m(R)$ such that
\[
PFQ=
\begin{pmatrix}
M&0_{r\times(m-r)}\\
0_{(\ell-r)\times r}&0_{(\ell-r)\times(m-r)}
\end{pmatrix},
\]
where $M\in R^{r\times r}$ is nonsingular
and $I_i(M)=I_i(F)$ for $1\le i\le r$.
Consequently, $M$ has the same determinantal
divisors as $F$  and
$J_i(M)=R$ for $1\le i\le r$.

Applying the result for square matrices, there exist
$U_1,V_1\in\GL_r(R)$ such that
$U_1MV_1=S_M$, where $S_M$ is  the Smith form of $M$.
Let
$
U_2=\diag(U_1,I_{\ell-r})$,
$V_2=\diag(V_1,I_{m-r})$.
Then
\[
\begin{aligned}
U_2PFQV_2
=
\begin{pmatrix}
S_M&0_{r\times(m-r)}\\
0_{(\ell-r)\times r}&0_{(\ell-r)\times(m-r)}
\end{pmatrix}
=S_F.
\end{aligned}
\]
Hence, we have $F\sim_R S_F$.
\end{proof}

\begin{remark}
The condition $\gcd(p,q)=1$ in
Theorem~\ref{thm:main} is  merely a normalization.
Indeed, if $P,Q\in K[x_1]$ with $P\ne0$
and $h=\gcd(P,Q)$,  we can write $P=hp$ and $Q=hq$.
Then $\gcd(p,q)=1$ and
\[
f(Px_n+Q)^t=(fh^t)(px_n+q)^t.
\]
 So the common factor $h$ can be absorbed
into the univariate coefficient $f$.
\end{remark}

%\section{Algorithm and example}\label{sec:algorithm}
\section{ A constructive algorithm for Smith form reduction}\label{sec:algorithm}

%In this section, we present three algorithms
%for Smith reduction based on the preceding results.
%The constructive algorithms for the Quillen-Suslin theorem
%and the computation of free bases of projective modules
%over polynomial rings are given in
%\cite{LogarSturmfels,Yengui}.
%The Maple package \texttt{QuillenSuslin},
%available at
%\url{https://who.rocq.inria.fr/Alban.Quadrat/QuillenSuslin/download.html},
%provides implementations for computing such free bases
%and completing unimodular matrices.
%Recall that
%$R=K[x_1,\ldots,x_n]$,
%$R_0=K[x_1,x_n]$
%and $\Lambda=R_p$.
Based on the constructive proof of
Theorem~\ref{thm:main}, we develop
Algorithm~\ref{alg:global} to determine
Smith equivalence and compute the
corresponding unimodular matrices.
The auxiliary procedures are described
in Appendix~A. 
For the algorithmic results, we assume that the computational hypotheses of the algorithms cited in Appendix~A are satisfied.
The Maple code for this paper is available at \url{https://github.com/czmath/StructuredSmith}.

\begin{algorithm}[H]
\caption{SmithForm$(F)$}
\label{alg:global}
\footnotesize
\KwIn{$F\in R^{\ell\times m}$ of rank $r>0$,
$d_r(F)=f\varphi^t$, where
$\varphi=px_n+q$,
$f,p\in K[x_1]\setminus\{0\}$,
$q\in K[x_1]$, $\gcd(p,q)=1$, and $t\ge0$.}
\KwOut{An index $i$ with $J_i(F)\ne R$, or
$(S_F,P,Q)$ with $PFQ=S_F$.}

Compute $S_F=\diag(\sigma_1,\ldots,\sigma_r,{\bf 0})\in R^{\ell\times m}$ and reduced Gr\"obner bases
$\mathcal G_i$ of $J_i(F)$ for $1\le i\le r$\;
\If{$\mathcal G_i\ne\{1\}$ for some $i$}{
  \Return $i$\;
}

$(P',M,Q')\gets\mathsf{BlockReduce}_R(F)$\;
$D_M\gets S_M = \diag(\sigma_1,\ldots,\sigma_r)$, with $\det D_M=\det M$\;

\uIf{$r=1$}{
  $(U,V)\gets(I_1,I_1)$\;
}
\uElseIf{$t=0$}{
  $(D_M,U,V)\gets\mathsf{CoeffSmith}_R(M)$\;
}
\Else{
  Factor $f=gh$ with
  $\gcd(h,p)=1$ and $g\mid p^e$ for some integer $e\ge1$\;
  $b\gets h\varphi^t$\;
  $(G,H)\gets\mathsf{CoprimeSplit}_R(M,g,b)$\;

  $(D_G,U_G,V_G)\gets\mathsf{CoeffSmith}_R(G)$\;
  $(B,C)\gets\mathsf{CoprimeSplit}_\Lambda
  (M,f,\varphi^t)$\;
  $(D_B,L_B,V_B)\gets\mathsf{CoeffSmith}_\Lambda(B)$\;

  Write $D_M=\diag(a_1\varphi^{s_1},
  \ldots,a_r\varphi^{s_r})$,
  where $0\le s_1\le\cdots\le s_r$
  and $D_B=\diag(a_1,\ldots,a_r)$\;

  $(P_\varphi,T,D)\gets
  (L_B,\varphi^{-s_1}V_B^{-1}C,
  \varphi^{s_1}D_B)$\;

  \For{$i=2$ \KwTo $r$}{
    $k\gets i-1$\;
    \For{$j=1$ \KwTo $s_i-s_{i-1}$}{
      $h_0\gets s_{i-1}+j-1$\;
      $(U_1,T_1)\gets\mathsf{PhiExtract}(T,k)$\;
      $W\gets DU_1^{-1}
      \diag(I_k,\varphi I_{r-k})$\;
      $(D^+,L,V)\gets\mathsf{PhiMerge}
      (W,U_1^{-1},D,k,h_0)$\;

      $(P_\varphi,T,D)\gets
      (LP_\varphi,V^{-1}T_1,D^+)$\;
    }
  }

  $Q_\varphi\gets T^{-1}$\;

$(U,V)\gets(I_r,I_r)$\;

\For{$z=x_{n-1},\ldots,x_2$}{
  $(A,B)\gets\mathsf{Specialize}
  (M,G,H,P_\varphi,Q_\varphi,
  U_G,V_G;z,p,b)$\;

  $(U,V)\gets(AU,VB)$\;

  $(M,G,H,P_\varphi,Q_\varphi,U_G,V_G)
  \gets
  (M,G,H,P_\varphi,Q_\varphi,U_G,V_G)|_{z=0}$\;
}

$(U_b,V_b)\gets\mathsf{BivariateLift}
(M,D_M,P_\varphi,Q_\varphi,
G,H,U_G,V_G;g,b)$\;

$(U,V)\gets(U_bU,VV_b)$\;

}

$(P,Q)\gets
(\diag(U,I_{\ell-r})P',
Q'\diag(V,I_{m-r}))$\;
\Return $(S_F,P,Q)$.
\end{algorithm}

\newpage

\begin{theorem}
%Algorithm~\ref{alg:global} outputs as specified
%within a finite number of steps.
Algorithm~\ref{alg:global} terminates and produces the specified output.
\end{theorem}

\begin{proof}
We first establish the correctness of
Algorithm~\ref{alg:global}.
The reduced-minor test in lines 1--3 follows from
Theorem~3.17, and the block reduction in lines 4--5
is justified by Lemma~3.2.
The coprime factorizations in lines 11--15 follow from
Lemmas~3.3 and~3.5, while the calls to
$\mathsf{CoeffSmith}$ are justified by Lemma~2.7
and Proposition~3.4.

The localized reduction in lines 17--27 follows the
constructive proof of Theorem~3.9.
The successive specialization in lines 28--32 and
the bivariate lifting in lines 33--34 are justified
by the constructive proofs of Theorems~3.17 and~3.15,
respectively, as implemented in Appendix~A.
Let $M_0$ denote the nonsingular block returned by
$\mathsf{BlockReduce}$.
The extraction updates preserve $P_\varphi M_0=DT$, since
\[
(LP_\varphi)M_0=LWT_1=D^+(V^{-1}T_1).
\]
Thus, at the end of the extraction loop,
$P_\varphi M_0Q_\varphi=D_M$.
During specialization, the identity $UM_0V=M$ is preserved
by $(U,V)\leftarrow(AU,VB)$, because
\[
(AU)M_0(VB)=AMB=M|_{z=0}.
\]
Finally, $U_bMV_b=D_M$ gives
$(U_bU)M_0(VV_b)=D_M$.
The block extensions therefore yield $PFQ=S_F$.

For termination, the total number of iterations of the inner loop is $\sum_{i=2}^{r}(s_i-s_{i-1})=s_r-s_1$, and the
specialization loop involves at most $n-2$
variables.
The remaining steps invoke finite Gr\"obner
basis computations and the constructive
procedures described in Appendix~A.
Hence the algorithm terminates within
a finite number of steps.
\end{proof}

The following example illustrates how Algorithm~\ref{alg:global} reduces a trivariate polynomial matrix to its Smith form. %over a three-variable polynomial ring.

\begin{example}\label{ex:singleworked}
Let $R=\mathbb Q[x_1,x_2,x_3]$ and consider
$$
\begingroup
\setlength{\arraycolsep}{3pt}
F=
\begin{pmatrix}
x_1^2
&0
&-x_1-1\\
x_1^2x_2
&x_1(x_1+1)(x_1^2x_3+x_1+1)
&-x_2(x_1+1)\\
x_1^2(x_1+1)^2(x_1+1+2x_1^2x_3)
&x_1x_3(x_1+1)(x_1^2x_3+x_1+1)
&x_1^4(x_1+1)^2x_3^2
\end{pmatrix}.
\endgroup
$$
A direct computation gives
$
d_1(F)=1$,$
d_2(F)=x_1(x_1+1)(x_1^2x_3+x_1+1),
$
and
$
d_3(F)=x_1^3(x_1+1)^3(x_1^2x_3+x_1+1)^3.
$
The reduced Gr\"obner basis of the ideal generated by the $i\times i$ reduced minors of $F$ is $\{1\}$ for each $i=1,2,3$.
Thus $J_i(F)=R$ for all $1\le i\le3$.

Set
\[
f=x_1^3(x_1+1)^3,\qquad
p=x_1^2,\qquad q=x_1+1,\qquad
\varphi=px_3+q = x_1^2x_3+x_1+1.
\]
Since $\gcd(p,q)=1$, Theorem~\ref{thm:main}
implies that $F$ is equivalent to its Smith form
$$
S_F=\operatorname{diag}
\bigl(1,\,
x_1(x_1+1)\varphi,\,
x_1^2(x_1+1)^2\varphi^2\bigr).
$$
We now apply
Algorithm 1 to construct two unimodular matrices
$P,Q\in\mathrm{GL}_3(R)$ such that $PFQ=S_F$.
For $a\in R$, let $E_{ij}(a)=I_3+ae_{ij}$.

\noindent\textbf{Step 1.}
We first separate $x_1^3$ from $\det F$.
Set $M=F$, $g=x_1^3$ and $b=(x_1+1)^3\varphi^3$.
Applying the factorization procedure,
\[
(G,H):=\mathsf{CoprimeSplit}_R(M,g,b),
\]
we obtain $M=GH$, where
\[
G=
\begin{pmatrix}
1&0&0\\
x_2&x_1&0\\
0&x_1x_3&x_1^2
\end{pmatrix}\ \ 
\text{and}\ \ 
H=
\begin{pmatrix}
x_1^2&0&-x_1-1\\
0&(x_1+1)\varphi&0\\
(x_1+1)^2(x_1+2x_1^2x_3+1)&0&
x_1^2(x_1+1)^2x_3^2
\end{pmatrix}.
\]
In particular,
$
\det G=g$, $\det H=b.
$

\noindent\textbf{Step 2.}
We compute the Smith reductions.
First, applying
\[
(D_G,U_G,V_G):=\mathsf{CoeffSmith}_R(G),
\]
we may take
\[
D_G=\diag(1,x_1,x_1^2),\qquad V_G=I_3,
\]
and
\[
U_G=
\begin{pmatrix}
1&0&0\\
-x_2&1&0\\
x_2x_3&-x_3&1
\end{pmatrix}.
\]
Thus $U_GG=D_G$.
Next, over $\Lambda$, applying
\[
(B,C):=\mathsf{CoprimeSplit}_\Lambda
(M,f,\varphi^3),
\]
we may take
\[
B=
\begin{pmatrix}
1&0&0\\
x_2&x_1(x_1+1)&0\\
0&x_1x_3(x_1+1)&x_1^2(x_1+1)^2
\end{pmatrix}\ \ 
\text{and}\ \ 
C=
\begin{pmatrix}
x_1^2&0&-x_1-1\\
0&\varphi&0\\
x_1+2x_1^2x_3+1&0&x_1^2x_3^2
\end{pmatrix}.
\]
Then $M=BC$, with
$\det B=f$ and $\det C=\varphi^3$.
Applying
\[
(D_B,L_B,V_B):=\mathsf{CoeffSmith}_\Lambda(B),
\]
we have
\[
D_B=\diag
(1,x_1(x_1+1),x_1^2(x_1+1)^2),
\quad L_B=U_G,\quad V_B=I_3.
\]

The $\varphi$-exponents are
$(s_1,s_2,s_3)=(0,1,2)$.
Initialize
\[
(P_\varphi,T,D)=(U_G,C,D_B).
\]

For $i=2$, apply
\[
(U_1,T_1):=\mathsf{PhiExtract}(T,1),
\]
where
\[
U_1=E_{31}\left(\frac{x_1+1}{x_1^2}\right),
\qquad
T_1=
\begin{pmatrix}
x_1^2&0&-x_1-1\\
0&1&0\\
2&0&x_3-(x_1+1)/x_1^2
\end{pmatrix}.
\]
Set $E_1=\diag(1,\varphi,\varphi)$ and
$W_1=DU_1^{-1}E_1$.
Applying
\[
(D^{(1)},L_1,V_1):=
\mathsf{PhiMerge}(W_1,U_1^{-1},D,1,0),
\]
we obtain
$
L_1=E_{31}((x_1+1)^3)$, $V_1=I_3
$
and
$
D^{(1)}=
\diag(1,x_1(x_1+1)\varphi,
x_1^2(x_1+1)^2\varphi).
$

For $i=3$, we compute
\[
(U_2,T_2):=\mathsf{PhiExtract}(T_1,2),
\]
where
\[
U_2=E_{31}\left(-\frac{2}{x_1^2}\right),
\qquad
T_2=
\begin{pmatrix}
x_1^2&0&-x_1-1\\
0&1&0\\
0&0&x_1^{-2}
\end{pmatrix}.
\]
Set $E_2=\diag(1,1,\varphi)$ and
$W_2=D^{(1)}U_2^{-1}E_2$.
Applying
\[
(D^{(2)},L_2,V_2):=
\mathsf{PhiMerge}
(W_2,U_2^{-1},D^{(1)},2,1),
\]
we obtain
$
L_2=E_{31}(-2(x_1+1)^2\varphi),
$ $V_2=I_3$
and $D^{(2)}=D_M$.

Consequently,
\[
P_\varphi=L_2L_1U_G,\qquad
Q_\varphi=T_2^{-1}
=
\begin{pmatrix}
x_1^{-2}&0&x_1+1\\
0&1&0\\
0&0&x_1^2
\end{pmatrix},
\]
which satisfy
$
P_\varphi MQ_\varphi=D_M$
over $\Lambda$.

\noindent\textbf{Step 3.}
We now eliminate the additional variable $x_2$.
Applying
\[
(A_2,B_2):=\mathsf{Specialize}
(M,G,H,P_\varphi,Q_\varphi,
U_G,V_G;x_2,p,b),
\]
we may take
\[
A_2=E_{21}(-x_2),\qquad B_2=I_3.
\]
Indeed, the $p$-local and $b$-local
transformations both give this pair.
Hence
\[
M_0:=A_2MB_2=M(x_1,0,x_3).
\]

Let
\[
\widehat G=G|_{x_2=0},\qquad
\widehat P_\varphi=P_\varphi|_{x_2=0},
\qquad
\widehat U_G=U_G|_{x_2=0}.
\]
Applying the bivariate lifting procedure,
\[
\begin{aligned}
(U_b,V_b):=\mathsf{BivariateLift}(
M_0,D_M,\widehat P_\varphi,Q_\varphi,
\widehat G,H,\widehat U_G,V_G;g,b),
\end{aligned}
\]
we obtain a pair satisfying
$U_bM_0V_b=D_M$.

We directly take
\[
U_b=L\widehat U_G,
\]
where
$
L=E_{31}\bigl(
-x_1^2(x_1+1)^2
(x_1+1+2x_1^2x_3+x_1^2(x_1-1)x_3^2)
\bigr)$
and
\[
V_b=
\begin{pmatrix}
1&0&x_1+1\\
0&1&0\\
x_1-1&0&x_1^2
\end{pmatrix}.
\]

\noindent\textbf{Step 4.}
Combining the preceding steps, Algorithm~\ref{alg:global} returns
$
P=U_bA_2=LU_G$, $Q=B_2V_b=V_b.
$
A direct computation gives
\[
P=
\begin{pmatrix}
1&0&0\\
-x_2&1&0\\
x_2x_3-x_1^2(x_1+1)^2
(x_1+1+2x_1^2x_3+x_1^2(x_1-1)x_3^2)
&-x_3&1
\end{pmatrix}\ \ 
\text{and}\ \ 
Q=
\begin{pmatrix}
1&0&x_1+1\\
0&1&0\\
x_1-1&0&x_1^2
\end{pmatrix}.
\]
%Both matrices belong to $\mathrm{SL}_3(R)$.
Therefore, we have
$
PFQ=S_F.
$

\end{example}

\section{Generalization to the case $q\in K[x_1,\ldots,x_{n-1}]$}\label{subsec:extensions}

Let $p\in K[x_1]\setminus\{0\}$ and
$q\in K[x_1,\ldots,x_{n-1}]$ satisfy
$\langle p,q\rangle=K[x_1,\ldots,x_{n-1}]$, and set $\psi=px_n+q$.
As before, let $R=K[x_1,\ldots,x_n]$,
$\Lambda=R_p$, and
$S=K[x_1,\ldots,x_{n-1}]_p$.
Choose $a,b\in K[x_1,\ldots,x_{n-1}]$ such that
$ap+bq=1$. Then $\psi$ is primitive and irreducible, and
$p(a-bx_n)+b\psi=1$ gives $\langle p,\psi\rangle=R$.
Since specialization of $x_2,\ldots,x_{n-1}$ may change $\psi$, we use the
following simultaneous substitution in these variables and $x_n$.

\begin{lemma}\label{lem:factorpreserving}
Let $0\ne f\in K[x_1]$ satisfy $\gcd(f,p)=1$,
and let $d=f\psi^t$, where $t\ge0$.
For an indeterminate $u$, let $x_j(u)=(1-pu)x_j$ for $2\le j\le n-1,$
and define
\begin{equation}\label{eq:factorpreserving}
x_n(u)=x_n+
\frac{q(x_1,x_2,\ldots,x_{n-1})
-q(x_1,x_2(u),\ldots,x_{n-1}(u))}{p}.
\end{equation}
Then $x_j(u)\in R[u]$ for $2\le j\le n$, and
$
px_n(u)+q(x_1,x_2(u),\ldots,x_{n-1}(u))
=\psi.
$
If $F\in R^{\ell\times\ell}$ satisfies \(\det F = d\)
and $J_i(F)=R$ for $1\le i\le\ell$, then
$
F(x_1,x_2(u),\ldots,x_n(u))
\sim_{R[u]}F.
$
\end{lemma}
\begin{proof}
Let
\[
q_u=q(x_1,(1-pu)x_2,\ldots,(1-pu)x_{n-1}).
\]
A monomial of total degree $j$ in
$x_2,\ldots,x_{n-1}$ is multiplied by
$(1-pu)^j$. 
Since $p\mid 1-(1-pu)^j$, we have
$q-q_u\in pR[u]$, and hence $x_n(u)\in R[u]$.
Thus the substitution defines a
$K$-algebra homomorphism $\Phi_u:R\to R[u]$
given by
\[
\Phi_u(x_j)=
\begin{cases}
x_1, & j=1,\\
(1-pu)x_j, & 2\le j\le n-1,\\
x_n+(q-q_u)/p, & j=n.
\end{cases}
\]
By the definition of $x_n(u)$, we have
\[
px_n(u)+q(x_1,x_2(u),\ldots,x_{n-1}(u))
=px_n+q=\psi.
\]
Moreover, $x_j(0)=x_j$ for $2\le j\le n$,
so $\Phi_0=\mathrm{id}_R$.
Applying $\Phi_u$ entrywise to $F$,
we obtain $$M(u)=\Phi_u(F)=F(x_1,x_2(u),\ldots,x_n(u)),$$
 with
$M(0)=F$ and $\det M(u)=\Phi_u(f\psi^t)=d.$
Let
\[
D=S_F=\diag(g_1\psi^{s_1},\ldots,
g_\ell\psi^{s_\ell})
\]
be the Smith form of $F$, where
$g_i\in K[x_1]$, $g_i\mid g_{i+1}$,
and $0\le s_1\le\cdots\le s_\ell$.
Since \(p\) is invertible in \(S\), the identity \(x_n=(\psi-q)/p\) gives \(\Lambda=S[\psi]\). The proof of Theorem~\ref{thm:mixed} applies to this polynomial ring with \(\psi\) in place of \(\varphi\). Hence there exist \(P,Q\in\mathrm{GL}_{\ell}(\Lambda)\) such that \(PFQ=D\).
Since $\Phi_u(p)=p$, the homomorphism
$\Phi_u$ extends to $\Lambda$.
Let
\[
U_p(u)=P^{-1}\Phi_u(P),\qquad
V_p(u)=\Phi_u(Q)Q^{-1}.
\]
Both matrices belong to $\GL_\ell(\Lambda[u])$.
Since $\Phi_u(D)=D$, we obtain
\begin{equation}\label{eq:factorpreserving-local}
\begin{aligned}
U_p(u)M(u)V_p(u)
=P^{-1}\Phi_u(PFQ)Q^{-1}
=P^{-1}DQ^{-1}=F.
\end{aligned}
\end{equation}
Over $R_d[u]$, both $M(u)$ and $F$
are invertible. Hence
$
FM(u)^{-1}\in\GL_\ell(R_d[u])
$
and
$
FM(u)^{-1}M(u)=F.
$
Moreover, $\gcd(f,p)=1$ gives
$\langle p,f\rangle=R$.
Together with $\langle p,\psi\rangle=R$,
we deduce
\[
\langle p,d\rangle=R.
\]
Let $\mathfrak m$ be a maximal ideal of $R$.
At least one of $p$ and $d$ lies outside
$\mathfrak m$, so the preceding equivalences
give
\[
M(u)\sim_{R_{\mathfrak m}[u]}F
\]
for every maximal ideal $\mathfrak m$ of $R$.
Since $M(0)=F$, Lemma~\ref{thm:localglobal}
provides $L(u),V(u)\in\GL_\ell(R[u])$
such that
\begin{equation}\label{eq:factorpreserving-global}
L(u)M(u)V(u)=F.
\end{equation}
This proves the required equivalence.
\end{proof}

%\begin{proof}
%For a monomial of total degree $j$ in $\zz$, the rescaling multiplies that monomial by $(1-pu)^j$. The difference $1-(1-pu)^j$ is divisible by $p$. Applying this to each term of $q$ shows that the numerator in~\eqref{eq:factorpreserving} is divisible by $p$, so $y(u)$ is polynomial. Substitution in $py(u)+q(x,\zz(u))$ cancels the two changed occurrences of $q$, leaving $\psi$.
%
%Put $M(u)=F(x,\zz(u),y(u))$, and choose $D=S_F=\diag(g_1(x)\psi^{s_1},\ldots,g_\ell(x)\psi^{s_\ell})$ with $\det D=d$. We first compare $M(u)$ and $F$ after inverting $p$. In that ring, $y=(\psi-q)/p$, so $(R_n)_p=K[x,1/p,\zz][\psi]$ and $\psi$ can be used as a polynomial variable. Theorem~\ref{thm:mixed} gives an equivalence $F\sim D$ there.
%The substitution~\eqref{eq:factorpreserving} fixes $x$, $p$, and $\psi$. It therefore fixes $D$ and extends to a ring homomorphism $(R_n)_p\to(R_n)_p[u]$. Apply it to a fixed pair of Smith multipliers for $F$ and to their inverses. The resulting matrices remain inverse, and they reduce $M(u)$ to the same matrix $D$. Thus $M(u)\sim D\sim F$ over $(R_n)_p[u]$.
%
%Both $M(u)$ and $F$ have determinant $d$, so they are invertible over $(R_n)_d[u]$. The conditions $\gcd(f,p)=1$ and $(p,\psi)=R_n$ give $(p,d)=R_n$. Every maximal ideal of $R_n$ therefore omits $p$ or $d$, and the preceding comparisons give $M(u)\sim F$ over $(R_n)_{\mathfrak m}[u]$ at every maximal ideal. Finally, $M(0)=F$. Theorem~\ref{thm:localglobal} with coefficient ring $R_n$ and parameter $u$ now proves the claimed equivalence.
%\end{proof}

We next specialize $u$ so that the additional variables
vanish modulo the determinant.

\begin{proposition}\label{prop:multivariatecoprime}
Let $f,p\in K[x_1]\setminus\{0\}$ and $q\in K[x_1,\ldots,x_{n-1}]$ satisfy $\langle p,q\rangle=K[x_1,\ldots,x_{n-1}]$ and $\gcd(f,p)=1$, and let $\psi=px_n+q$. If $F\in R^{\ell\times\ell}$ has $\det F= f\psi^t$ for $t\ge0$ and $J_i(F)=R$ for $1\le i\le\ell$, then $F\sim_R S_F$.
\end{proposition}
\begin{proof}
The case $n=2$ follows from
Theorem~\ref{thm:bivariate}, so we may assume $n>2$.
If $t=0$, the conclusion follows from
Lemma~\ref{thm:univariate}.
We therefore suppose $t>0$.
 Let
$d=\det F=f\psi^t$ and  $D=S_F=\diag(\sigma_1,\ldots,\sigma_\ell)$
be the Smith form of $F$, where
$\sigma_i=g_i(x_1)\psi^{s_i}$ and
$\sigma_1\mid\cdots\mid\sigma_\ell$.

Let $R_0=K[x_1,x_n]$ and set
\[
F_0=F(x_1,0,\ldots,0,x_n),
\qquad
q_0=q(x_1,0,\ldots,0),
\]
and $\psi_0=px_n+q_0$.
A relation $ap+bq=1$ specializes to $\gcd(p,q_0)=1$.
The equalities
$I_i(F)=\langle(g_1\cdots g_i)\psi^{s_1+\cdots+s_i}\rangle$
specialize to the same expressions with $\psi_0$ in place of
$\psi$. 
Since $p\ne0$, we have $\psi_0\ne0$.
Consequently, $J_i(F_0)=R_0$
for $1\le i\le\ell$, and
the Smith form of $F_0$ is
\[
D_0=
\begin{pmatrix}
g_1\psi_0^{s_1} & & \\
& \ddots &\\
 & & g_\ell\psi_0^{s_\ell}
\end{pmatrix}.
\]
By Theorem~\ref{thm:bivariate}, there exist
$U_0,V_0\in\GL_\ell(R_0)$ such that
\begin{equation}\label{eq:extension-bivariate-normalization}
U_0F_0V_0=D_0.
\end{equation}

Since $\langle p,d\rangle=R$, there exist $\eta,\zeta\in R$ such that
$p\eta+d\zeta=1$.
For $2\le j\le n-1$, put $x_j^*=d\zeta x_j=(1-p\eta)x_j$.
Set $q^*=q(x_1,x_2^*,\ldots,x_{n-1}^*)$ and
$x_n^*=x_n+(q-q^*)/p$.
These are the substitutions in Lemma~\ref{lem:factorpreserving}
at $u=\eta$, and they satisfy $px_n^*+q^*=\psi$.
This yields the matrix
\[
F^*=
\bigl(F_{ij}(x_1,d\zeta x_2,\ldots,d\zeta x_{n-1},x_n^*)\bigr)
_{1\le i,j\le\ell}.
\]
Evaluating \eqref{eq:factorpreserving-global}
at $u=\eta$ gives
$L(\eta),V(\eta)\in\GL_\ell(R)$
with
\[
L(\eta)F^*V(\eta)=F.
\]
Since the substitution fixes $x_1$ and preserves
$\psi$, we have $\det F^*=f\psi^t=d$.

Since $d\mid x_j^*$ for $2\le j\le n-1$, we have
$F^*\equiv F_0(x_1,x_n^*)\pmod d$ and $q^*\equiv q_0\pmod d$.
It follows from $px_n^*+q^*=\psi$ that
$\psi_0(x_1,x_n^*)\equiv\psi\pmod d$.
Thus $D_0(x_1,x_n^*)\equiv D\pmod d$.
Define $U_1=U_0(x_1,x_n^*)$ and $V_1=V_0(x_1,x_n^*)$.
Their determinants are the same nonzero constants as those of
$U_0,V_0$, so both matrices remain unimodular.
Substitution in \eqref{eq:extension-bivariate-normalization} yields
\[
U_1F^*V_1
\equiv U_1F_0(x_1,x_n^*)V_1
=D_0(x_1,x_n^*)
\equiv D\pmod d.
\]
Hence
\[
E=U_1F^*V_1=D+dC
\]
for some $C\in R^{\ell\times\ell}$.
Since $\det F_0=\det D_0$, taking determinants
in $U_0F_0V_0=D_0$ gives
$\det U_0\det V_0=1$.
Thus $\det U_1\det V_1=1$, and hence
$\det E=\det F^*=d$.
By Lemma~\ref{lem:detcorrection}, there exists
$H\in\SL_\ell(R)$ such that $E=DH$.
Combining the three transformations, we obtain
\[
(U_1L(\eta)^{-1})F(V(\eta)^{-1}V_1H^{-1})=D.
\]
Both multipliers are unimodular over $R$, proving $F\sim_R D$.
\end{proof}

%To remove the condition $\gcd(f,p)=1$, we use the following equivalence for products of diagonal matrices.

\begin{lemma}\label{lem:comaximalproduct}
Let $D_1,D_2\in R^{\ell\times\ell}$ be
nonsingular diagonal matrices satisfying
$\langle\det D_1,\det D_2\rangle=R$,
and let $U\in\GL_\ell(R)$.
Then $D_1UD_2\sim_R D_1D_2$.
\end{lemma}

\begin{proof}
Since $\det U\in K^\times$, we may assume
that $\det U=1$.
Let $U_c=U(0,\ldots,0)\in\SL_\ell(K)$.
Since $\SL_\ell(K)=E_\ell(K)$, write
\[
U_c=\prod_{j=1}^s E_{i_jk_j}(c_j),
\qquad c_j\in K.
\]
Define
$
C(u)=\prod_{j=1}^s E_{i_jk_j}(uc_j)
\in\SL_\ell(K[u]).
$
Then $C(0)=I_\ell$ and $C(1)=U_c$.
For an indeterminate $u$, let
\[
W(u)=U(ux_1,\ldots,ux_n)U_c^{-1}C(u).
\]
Since $\det U=1$ and $C(u)\in\SL_\ell(K[u])$,
we have $W(u)\in\SL_\ell(R[u])$. Moreover,
$W(0)=I_\ell$ and  $W(1)=U.$
Let $N(u)=D_1W(u)D_2$. Then
$N(0)=D_1D_2$ and $N(1)=D_1UD_2$.

Let $\mathfrak m$ be a maximal ideal of $R$.
Since $\langle\det D_1,\det D_2\rangle=R$,
at least one of $\det D_1$ and $\det D_2$
lies outside $\mathfrak m$.
If $\det D_1\notin\mathfrak m$, then $D_1$ is invertible over $R_{\mathfrak m}$ and
\[
\bigl(D_1W(u)^{-1}D_1^{-1}\bigr)N(u)
=D_1D_2.
\]
If $\det D_2\notin\mathfrak m$, then $D_2$ is invertible over $R_{\mathfrak m}$, and
\[
N(u)\bigl(D_2^{-1}W(u)^{-1}D_2\bigr)
=D_1D_2.
\]
Thus, we have
$
N(u)\sim_{R_{\mathfrak m}[u]}N(0).
$
Since $\mathfrak m$ was arbitrary, by Lemma~\ref{thm:localglobal},
we obtain
\[
N(u)\sim_{R[u]}N(0).
\]
Evaluating at $u=1$ gives
$D_1UD_2\sim_R D_1D_2$.
%This completes the proof.
\end{proof}

%\begin{proof}
%For $\ell=1$, remove the unit $U$. Suppose $\ell\ge2$. The determinant of $U$ is a nonzero constant. A constant diagonal row scaling that commutes with $A$ allows us to replace $U$ by a matrix of determinant $1$. It suffices to prove the result for this normalized matrix.
%
%We shall connect $U$ to the identity by a polynomial matrix with determinant $1$, so that Theorem~\ref{thm:localglobal} can be applied to the corresponding products with $A$ and $B$. Put $U_c=U(0,\ldots,0)\in\SL_\ell(K)$. Factor $U_c$ into elementary matrices over $K$ and multiply each elementary coefficient by a new parameter $u$. Their product $C(u)\in\SL_\ell(K[u])$ satisfies $C(0)=I_\ell$ and $C(1)=U_c$. Thus $W(u)=U(ux,u\zz,uy)U_c^{-1}C(u)$ has determinant $1$, with $W(0)=I_\ell$ and $W(1)=U$. %This construction does not require $U$ itself to be elementary over $R_n$.
%
%Keep $A$ and $B$ fixed and let $N(u)=AW(u)B$. At a maximal localization of $R_n$, one of $A$ and $B$ is invertible because their determinants generate the unit ideal. If $A$ is invertible, left multiplication by $AW(u)^{-1}A^{-1}$ changes $N(u)$ into $AB$. If $B$ is invertible, right multiplication by $B^{-1}W(u)^{-1}B$ does the same. These multipliers and their inverses have entries in $(R_n)_{\mathfrak m}[u]$. Hence $N(u)\sim N(0)=AB$ at every maximal localization. Theorem~\ref{thm:localglobal} gives this equivalence over $R_n[u]$, and evaluation at $u=1$ gives $AUB\sim AB$. Restoring the initial constant row scaling completes the proof.
%\end{proof}

We now remove the condition $\gcd(f,p)=1$
and extend the result to rectangular and
rank-deficient matrices.

\begin{theorem}\label{cor:multivariateq}
Let $F\in R^{\ell\times m}$ have rank $r>0$ and
$d_r(F)=f\psi^t$, where $\psi=px_n+q$,
$f,p\in K[x_1]\setminus\{0\}$,
$q\in K[x_1,\ldots,x_{n-1}]$,
$\langle p,q\rangle=K[x_1,\ldots,x_{n-1}]$,
and $t$ is a positive integer.
Then $F\sim_R S_F$ if and only if
$J_i(F)=R$ for $1\le i\le r$.
\end{theorem}

\begin{proof}
Necessity follows from Lemma~\ref{lem:invariance}.
Assume that $J_i(F)=R$ for $1\le i\le r$.
By Lemma~\ref{lem:squareblock}, choose
$P'\in\GL_\ell(R)$ and $Q'\in\GL_m(R)$ such that
\begin{equation}\label{eq:cor320-squareblock}
P'FQ'=
\begin{pmatrix}
M & 0_{r\times(m-r)}\\
0_{(\ell-r)\times r} & 0_{(\ell-r)\times(m-r)}
\end{pmatrix},
\end{equation}
where $M$ is nonsingular and $I_i(M)=I_i(F)$ for $1\le i\le r$.
Thus $J_i(M)=R$ and  $\det M=f\psi^t$.

Write $f=f_0f_1$, where $f_0$ contains all irreducible factors of
$f$ dividing $p$, with their full multiplicities, and let
$\delta=f_1\psi^t$.
Then $\gcd(f_1,p)=1$ and $f_0\mid p^e$ for some $e\ge1$.
Choose $a,b\in K[x_1,\ldots,x_{n-1}]$ with $ap+bq=1$.
The identity $p(a-bx_n)+b\psi=1$ gives
$\langle p,\psi\rangle=R$.
Since $f_1$ and $\psi$ are units modulo $p$, we have
$\langle p,\delta\rangle=R$, and consequently
\[
R=\langle p^e,\delta\rangle
\subseteq\langle f_0,\delta\rangle\subseteq R.
\]
Lemma~\ref{lem:splitting} therefore gives $M=G_0G_1$, where
$\det G_0=f_0$, $\det G_1=\delta$, and
$J_i(G_0)=J_i(G_1)=R$ for $1\le i\le r$.

Let $\alpha_i,\beta_i$ be the invariant factors of $G_0,G_1$.
They satisfy $\alpha_i\mid\alpha_{i+1}$,
$\beta_i\mid\beta_{i+1}$, and
$\alpha_i\beta_i=\sigma_i$, where $\sigma_i$ is the
corresponding nonzero invariant factor of $F$.
Let $D_\alpha=\diag(\alpha_1,\ldots,\alpha_r)$ and
$D_\beta=\diag(\beta_1,\ldots,\beta_r)$.
Lemma~\ref{thm:univariate} gives
$P_0,Q_0\in\GL_r(R)$ with $P_0G_0Q_0=D_\alpha$.
Proposition~\ref{prop:multivariatecoprime} gives
$P_1,Q_1\in\GL_r(R)$ with $P_1G_1Q_1=D_\beta$.
Since $P_0G_0Q_0=D_\alpha$ and
$P_1G_1Q_1=D_\beta$, the factorization
$M=G_0G_1$ gives
\begin{equation}\label{eq:extension-product-reduction}
\begin{aligned}
P_0MQ_1
=(P_0G_0Q_0)(Q_0^{-1}P_1^{-1})(P_1G_1Q_1)
=D_\alpha W D_\beta,
\end{aligned}
\end{equation}
where $W=Q_0^{-1}P_1^{-1}\in\GL_r(R)$.
Since
$\langle\det D_\alpha,\det D_\beta\rangle
=\langle f_0,\delta\rangle=R$,
Lemma~\ref{lem:comaximalproduct} supplies
$L,Q\in\GL_r(R)$ with
$L(D_\alpha W D_\beta)Q=D_\alpha D_\beta$.
Set \(U_r=LP_0\) and \(V_r=Q_1Q\). Equation~\eqref{eq:extension-product-reduction} gives
\[
U_rMV_r
=L(P_0MQ_1)Q
=L(D_\alpha W D_\beta)Q
=D_\alpha D_\beta
=\operatorname{diag}(\sigma_1,\ldots,\sigma_r).
\]
Both \(U_r\) and \(V_r\) are unimodular.
 Combined with \eqref{eq:cor320-squareblock}, we obtain
\[
\begin{pmatrix}
U_r & 0_{r\times(\ell-r)}\\
0_{(\ell-r)\times r} & I_{\ell-r}
\end{pmatrix}
(P'FQ')
\begin{pmatrix}
V_r & 0_{r\times(m-r)}\\
0_{(m-r)\times r} & I_{m-r}
\end{pmatrix}
=
\begin{pmatrix}
\diag(\sigma_1,\ldots,\sigma_r) & 0_{r\times(m-r)}\\
0_{(\ell-r)\times r} & 0_{(\ell-r)\times(m-r)}
\end{pmatrix}
=S_F.
\]
Therefore, we have $F\sim_R S_F$.
\end{proof}

Theorem~\ref{cor:multivariateq} also applies when
$P\in K[x_1]\setminus\{0\}$ and
$Q\in K[x_1,\ldots,x_{n-1}]$ satisfy
$\langle P,Q\rangle=\langle h\rangle$
for some nonzero $h\in K[x_1]$.
Indeed, writing $P=hp$ and $Q=hq$ gives
$\langle p,q\rangle=K[x_1,\ldots,x_{n-1}]$,
and $f(Px_n+Q)^t=(fh^t)(px_n+q)^t.$

The extension to multivariate $q$ in
Theorem~\ref{cor:multivariateq} is also constructive.
Following its proof, Algorithm~\ref{alg:global}
can be applied to the bivariate specialization
of the appropriate matrix factor.
The polynomial substitution in Lemma~\ref{lem:factorpreserving},
together with constructive local-global patching
and the subsequent matrix reductions,
then yields the required unimodular matrices over $R$.

\section{Conclusions}\label{sec:conclusions}

In this paper, we studied the equivalence between a class of multivariate polynomial matrices and their Smith forms, where the highest-order determinantal divisor has the form
$f(x_1)(p(x_1)x_n+q(x_1))^t$, with
$f,p\in K[x_1]\setminus\{0\}$, $q\in K[x_1]$,
$\gcd(p,q)=1$, and $t\ge0$.
Such a matrix is equivalent to its Smith form if
and only if the reduced minors of each
order generate the unit ideal.
Our proof combines constructive techniques in the bivariate case with a local--global principle to obtain the multivariate result. Based on these constructive arguments, we developed a Smith form reduction algorithm that tests the equivalence criterion using polynomial GCD and Gr\"obner basis computations and explicitly constructs the corresponding unimodular transformation matrices whenever the criterion holds. We also illustrated the algorithm with a trivariate example and extended the equivalence criterion to a broader class of linear factors.
%We solved the equivalence problem by a constructive method.
%We first addressed the bivariate case by combining localization at $p$, matrix factorizations with comaximal determinants, and the lifting of elementary matrices. We then used a local-global principle to eliminate the additional variables while preserving equivalence, thereby reducing the multivariate problem to the bivariate case. 
%These criteria can be checked by computing
%Gr\"obner bases of the reduced-minor ideals of the given matrix.
%Based on the constructive proofs, we developed
%a Smith reduction algorithm for computing
%the corresponding transformation matrices
%and provided an illustrative example. Furthermore, we extended the result to the case
%$q\in K[x_1,\ldots,x_{n-1}]$ satisfying
%$\langle p,q\rangle=K[x_1,\ldots,x_{n-1}]$.
%The extension to multivariate $q$ is also constructive.

%Extending the criterion to products of several
%non-monic linear factors and to more general
%leading coefficients deserves further investigation.

\appendix
\section{Computational procedures}

We describe the auxiliary procedures used in
Algorithm~\ref{alg:global}.
Throughout this appendix, let
$R=K[x_1,\ldots,x_n]$, $R_0=K[x_1,x_n]$,
$\Lambda=R_p$, and
$S=K[x_1,\ldots,x_{n-1}]_p$.
As before, $\varphi=px_n+q$, where
$p,q\in K[x_1]$, $p\ne0$, and $\gcd(p,q)=1$.

We use the following four constructive routines.
The routine $\mathsf{ZLPFact}_R$ computes a ZLP
factorization of a polynomial matrix  over $R$
\cite[Appendix~A.3]{Lu2024}.
The routines $\mathsf{QSComplete}_R$ and
$\mathsf{QSFreeBasis}_R$ compute unimodular
completions and free bases of finitely generated
projective modules over $R$, respectively,
using constructive Quillen--Suslin algorithms
\cite{LogarSturmfels,Yengui}. The corresponding routines for $S$ and $\Lambda$ are based on the constructive Quillen--Suslin algorithm for polynomial rings over the principal ideal domain $K[x_1]_p$; see~\cite{GV2002}.

Finally, the routine $\mathsf{CoeffSmith}_R$~\cite[Algorithms~2 and~3]{Lu2024} takes as input
a matrix $N\in R^{\ell\times m}$ of rank $r>0$ satisfying
\[
d_r(N)\in K[x_1]\setminus\{0\},
\qquad J_i(N)=R \quad (1\le i\le r),
\]
and returns $(S_N,U,V)$, where $S_N$ is the Smith form of $N$,
$U\in\mathrm{GL}_{\ell}(R)$ and
$V\in\mathrm{GL}_{m}(R)$ satisfy $UNV=S_N$.
The versions over $S$ and $\Lambda$ have the same
specification, with $R$ replaced by the respective ring
and $K[x_1]$ by $K[x_1]_p$.
The local--global constructions below use
constructive Vaserstein patching
\cite[Theorem~44]{Yengui}.

\subsection{Procedure $\mathsf{BlockReduce}$  (derived from Lemma~\ref{lem:squareblock})}

\begin{algproc}{$(P,M,Q):=\mathsf{BlockReduce}_R(F)$}

\textbf{Input:}
$F\in R^{\ell\times m}$ of rank $r>0$ with
$J_i(F)=R$ for $1\le i\le r$.

\textbf{Output:}
$P\in\mathrm{GL}_\ell(R)$,
$Q\in\mathrm{GL}_m(R)$, and
$M\in R^{r\times r}$ such that
$
PFQ=
\begin{pmatrix}
M&0\\
0&0
\end{pmatrix}$,
$\det M=d_r(F).
$
\begin{procsteps}
\ProcStep{1}
Call
$
(C,H):=\mathsf{ZLPFact}_R(F,r),
$
so that $F=CH$ and $H\in R^{r\times m}$
is ZLP.

\ProcStep{2}
Set
$
Q:=\mathsf{QSComplete}_R(H)$,
$HQ=(I_r,0).
$

\ProcStep{3}
Call
$
(C_1,H_1):=\mathsf{ZLPFact}_R(C^\top,r)
$
and
$
V:=\mathsf{QSComplete}_R(H_1),
$
so that
$
C^\top=C_1H_1$ and $H_1V=(I_r,0).
$

\ProcStep{4}
Set $(P,M):=(V^\top,C_1^\top)$.
Compute
$
u:=\frac{d_r(F)}{\det M}\in R^\times$,
$E:=\operatorname{diag}(u,I_{r-1}).
$
Replace
$
(P,M)\gets
(\operatorname{diag}(E,I_{\ell-r})P,EM).
$
Return $(P,M,Q)$.

\end{procsteps}
\end{algproc}

\subsection{Procedure $\mathsf{CoprimeSplit}$  (derived from Lemma~\ref{lem:splitting})}

\begin{algproc}{$(G,H):=\mathsf{CoprimeSplit}_R(N,g,h)$}

\textbf{Input:}
$N\in R^{r\times r}$ with
$\det N=gh\ne0$, $\gcd(g,h)=1$,
and $J_i(N)=R$ for $1\le i\le r$.

\textbf{Output:}
$G,H\in R^{r\times r}$ satisfying
$
N=GH$, $\det G=g$, $\det H=h$,
 and $J_i(G)=J_i(H)=R$ for $1\le i\le r$.
\begin{procsteps}

\ProcStep{1}
Compute generators $(v_j,w_j)$ of the
column-syzygy module of
\[
(hI_r,-N)
\]
by a module Gr\"obner basis algorithm.
Let $L$ be the module generated by
their first $r$ coordinates $v_j$.
Thus
\[
L=\{v\in R^r:hv\in NR^r\}.
\]

\ProcStep{2}
Call
\[
(g_1,\ldots,g_r):=
\mathsf{QSFreeBasis}_R(L)
\]
and set $G:=(g_1,\ldots,g_r)$.

\ProcStep{3}
Set $H:=G^{-1}N$.
If $\det G\ne g$, set
$
u:=\frac{g}{\det G}$,
$E:=\operatorname{diag}(u,I_{r-1}),
$
and replace $(G,H)\gets(GE,E^{-1}H)$.
Return $(G,H)$.

\end{procsteps}
\end{algproc}

The procedure $\mathsf{CoprimeSplit}_\Lambda$
is defined by the same steps over $\Lambda$.

\subsection{Procedure $\mathsf{PhiExtract}$  (derived from Lemma~\ref{lem:completion})}

\begin{algproc}{$(U,T_1):=\mathsf{PhiExtract}(T,k)$}

\textbf{Input:}
$T\in\Lambda^{r\times r}$ and $1\le k<r$
such that
\[
\operatorname{rank}_{\operatorname{Frac}(S)}T(0)=k,
\qquad I_k(T(0))=S.
\]
Here $T(0)$ means evaluation at $\varphi=0$.

\textbf{Output:}
$U\in\mathrm{GL}_r(S)$ and
$T_1\in\Lambda^{r\times r}$ satisfying
\[
UT=E_kT_1,\qquad
E_k=\operatorname{diag}(I_k,\varphi I_{r-k}).
\]
\begin{procsteps}
\ProcStep{1}
Set $T_0:=T(0)$ and 
$
(C,H):=\mathsf{ZLPFact}_S(T_0,k),
$
where
$
T_0=CH, 
C\in S^{r\times k},  H\in S^{k\times r}.
$

\ProcStep{2}
Call
$
V:=\mathsf{QSComplete}_S(C^\top)$,
$ C^\top V=(I_k,0).
$

\ProcStep{3}
Set
\[
U:=V^\top,\qquad
T_1:=E_k^{-1}UT,
\]
dividing only the last $r-k$ rows of
$UT$ by $\varphi$.
Return $(U,T_1)$.
\end{procsteps}
\end{algproc}

\subsection{Procedure $\mathsf{BaseMerge}$ (derived from Lemma~\ref{lem:uniform})}

\begin{algproc}{$(L,V):=\mathsf{BaseMerge}(A,U,k)$}

\textbf{Input:}
$A=\operatorname{diag}(a_1,\ldots,a_r)$,
where $a_1\mid\cdots\mid a_r$ belong to
$K[x_1]_p$,
$U\in\mathrm{GL}_r(S)$, and $0\le k<r$.
Set $E_k=\operatorname{diag}(I_k,\varphi I_{r-k})$
and assume
$
I_i(AUE_k)=\langle a_1\cdots a_i\rangle\Lambda$ for $1\le i\le k.$

\textbf{Output:}
$L,V\in\mathrm{GL}_r(\Lambda)$ with
$
LAUE_kV=
\operatorname{diag}(a_1,\ldots,a_k,
\varphi a_{k+1},\ldots,\varphi a_r).
$
\begin{procsteps}
\ProcStep{1}
If $k=0$, return $(I_r,U^{-1})$.

\ProcStep{2}
Let $B$ be the first $k$ columns of $AU$.
Call $\mathsf{CoeffSmith}_S(B)$ to obtain
$P\in\mathrm{GL}_r(S)$ and
$V_0\in\mathrm{GL}_k(S)$ with
\[
PBV_0=
\begin{pmatrix}A_k\\0\end{pmatrix},
\qquad A_k=\operatorname{diag}(a_1,\ldots,a_k).
\]

\ProcStep{3}
Set
$\widehat V:=\operatorname{diag}(V_0,I_{r-k})$
and partition
$
PAU\widehat V=
\begin{pmatrix}
A_k&X\\
0&Z
\end{pmatrix}.
$
Compute $C:=A_k^{-1}X$ by exact division in $S$.

\ProcStep{4}
Call $\mathsf{CoeffSmith}_S(Z)$ to obtain
$P_2,Q_2\in\mathrm{GL}_{r-k}(S)$ with
$
P_2ZQ_2=
\operatorname{diag}(a_{k+1},\ldots,a_r).
$

\ProcStep{5}
Set
$
L:=\operatorname{diag}(I_k,P_2)P$, $
V:=\widehat V
\begin{pmatrix}
I_k&-\varphi C\\
0&I_{r-k}
\end{pmatrix}
\operatorname{diag}(I_k,Q_2).
$
Return $(L,V)$.
\end{procsteps}
\end{algproc}
For $k>0$, the block matrix in Step 3 is equivalent over $S$
to $A$. Its minors involving the first $i-1$ diagonal entries
and $X_{ij}$ show that $a_i\mid X_{ij}$. Hence
$C=A_k^{-1}X$ has entries in $S$. Clearing $X$ gives
$\operatorname{diag}(A_k,Z)\sim_S A$.
The $(k+1)\times(k+1)$ minors then show that every entry
of $Z$ is divisible by $a_{k+1}$. By Lemma~2.6,
\[
I_j(Z)=\langle a_{k+1}\cdots a_{k+j}\rangle S,
\qquad 1\le j\le r-k.
\]
Thus $Z$ has invariant factors $a_{k+1},\ldots,a_r$ and
$J_j(Z)=S$ for $1\le j\le r-k$, which justifies the call
to $\mathsf{CoeffSmith}_S$ in Step 4.

\subsection{Procedure $\mathsf{PhiMerge}$  (derived from Lemma~\ref{lem:raising})}

\begin{algproc}{$(D^+,L,V):=\mathsf{PhiMerge}(W,U,D,k,h)$}

\textbf{Input:}
$W=DUE_k$, where $U\in\mathrm{GL}_r(S)$,
$1\le k<r$,
$E_k=\operatorname{diag}(I_k,\varphi I_{r-k})$,
and
\[
D=\operatorname{diag}
(a_1\varphi^{s_1},\ldots,
a_k\varphi^{s_k},
a_{k+1}\varphi^h,\ldots,a_r\varphi^h),
\]
where $a_1\mid\cdots\mid a_r$ belong to
$K[x_1]_p$ and
$0\le s_1\le\cdots\le s_k\le h$.
Assume
\[
I_i(W)=
\langle(a_1\cdots a_i)
\varphi^{s_1+\cdots+s_i}\rangle\Lambda,
\qquad 1\le i\le k.
\]

\textbf{Output:}
$L,V\in\mathrm{GL}_r(\Lambda)$ and $D^+$
satisfying $LWV=D^+$, where
\[
D^+=\operatorname{diag}
(a_1\varphi^{s_1},\ldots,
a_k\varphi^{s_k},
a_{k+1}\varphi^{h+1},\ldots,
a_r\varphi^{h+1}).
\]
\begin{procsteps}
\ProcStep{1}
Set
$
D^+:=D\diag(I_k,\varphi I_{r-k}).
$
$
\tau:=\#\{i\in\{1,\ldots,k\}:s_i<h\}.
$
If $\tau=0$, set
$A:=\operatorname{diag}(a_1,\ldots,a_r)$,
call
$
(L,V):=\mathsf{BaseMerge}(A,U,k),
$
and return $(D^+,L,V)$.

\ProcStep{2}
If $\tau=k$, let $U_{11}$ be the leading
$k\times k$ block of $U$. Set
$
T_0:=\operatorname{diag}(U_{11}^{-1},I_{r-k})$.
Then
$UT_0=
\begin{pmatrix}
I_k&B\\
C&E
\end{pmatrix}.
$
Set
$
D_1:=\operatorname{diag}
(a_1\varphi^{s_1},\ldots,
a_k\varphi^{s_k})$,
$D_2:=\operatorname{diag}(a_{k+1},\ldots,a_r)$ and
$Z:=E-CB.
$
Compute
\[
\begin{aligned}
L:=
\begin{pmatrix}
I_k&0\\
-\varphi^hD_2CD_1^{-1}&I_{r-k}
\end{pmatrix}, \quad
V:=T_0
\begin{pmatrix}
I_k&-\varphi B\\
0&I_{r-k}
\end{pmatrix}
\operatorname{diag}(I_k,Z^{-1}).
\end{aligned}
\]
Return $(D^+,L,V)$.

\ProcStep{3}
If $0<\tau<k$, 
let $U_0$ be the submatrix consisting of
the first $\tau$ rows and first $k$ columns
of $U$.
Compute
$
V_k:=\mathsf{QSComplete}_S(U_0),
$
so that
$
U_0V_k=(I_\tau,0).
$

Set $T_0:=\operatorname{diag}(V_k,I_{r-k})$
and partition
$
UT_0=
\begin{pmatrix}
I_\tau&0&B\\
C&E&F
\end{pmatrix}.
$
Let
$
D_1:=\operatorname{diag}
(a_1\varphi^{s_1},\ldots,
a_\tau\varphi^{s_\tau}),$
$D_2 :=\operatorname{diag}(a_{\tau+1},\ldots,a_r),$
$Z :=(E,F-CB).$

\ProcStep{4}
Call
\[
(L_2,V_2):=\mathsf{BaseMerge}(D_2,Z,k-\tau).
\]
Set
$
A_0:=
\begin{pmatrix}
I_\tau&0\\
-\varphi^hD_2CD_1^{-1}&I_{r-\tau}
\end{pmatrix}$,
$B_0:=
\begin{pmatrix}
I_\tau&0&-\varphi B\\
0&I_{k-\tau}&0\\
0&0&I_{r-k}
\end{pmatrix}$,\\
$L:=\operatorname{diag}(I_\tau,L_2)A_0$ and
$V:=T_0B_0\operatorname{diag}(I_\tau,V_2).
$
Return $(D^+,L,V)$.
\end{procsteps}
\end{algproc}

\subsection{Procedure $\mathsf{Specialize}$ (derived from Theorem~\ref{thm:main})}
Fix $j$ with $2\le j\le n-1$, let $z=x_j$ and $\widehat{R}=K[x_1,\ldots,x_{j-1},x_{j+1},\ldots,x_n]$.
\begin{algproc}{$(A,B):=\mathsf{Specialize}(M,G,H,P,Q,U,V;z,p,b)$}

\textbf{Input:}
$M(z)=G(z)H(z)$ over $\widehat{R}[z]$, $p,b\in\widehat{R}\setminus\{0\}$, $\det H=b$, $\langle p,b\rangle=\widehat{R}$, and $P,Q\in\mathrm{GL}_r(\widehat{R}_p[z])$, $U,V\in\mathrm{GL}_r(\widehat{R}[z])$ satisfying $PMQ=D_M$ {over } $\widehat{R}_p[z]$, $UGV=D_G$ {over } $\widehat{R}[z]$, where $D_M,D_G$ are independent of $z$.

\textbf{Output:}
$A,B\in\mathrm{GL}_r(\widehat{R}[z])$ satisfying $AM(z)B=M(0)$.

\begin{procsteps}
\ProcStep{1}
Compute the $p$-local pair $A_p(z):=P(0)^{-1}P(z)$, and $B_p(z):=Q(z)Q(0)^{-1}$.

\ProcStep{2}
Compute the $b$-local pair
$$
A_b(z):=U(0)^{-1}U(z),\quad
B_b(z):=H(z)^{-1}V(z)V(0)^{-1}H(0).
$$

\ProcStep{3}
Let $E\ge 0$ be an integer bounding the denominator exponents
of all entries of
$A_p^{\pm1},B_p^{\pm1},A_b^{\pm1}$, and $B_b^{\pm1}$.
Choose an integer $e>2E$ and compute
$\alpha,\beta\in\widehat R$ such that
\[
\alpha p^e+\beta b^e=1.
\]

\ProcStep{4}
Set $\lambda:=\alpha p^e$. Form the two matrices
$$
L(z):=A_b(z)^{-1}A_b(\lambda z)A_p(\lambda z)^{-1}A_p(0),\ \ 
W(z):=B_p(0)B_p(\lambda z)^{-1}B_b(\lambda z)B_b(z)^{-1}.
$$
Set $(A,B):=(L(z)^{-1},W(z)^{-1})$.
Return $(A,B)$.
\end{procsteps}
\end{algproc}

\subsection{Procedure $\mathsf{BivariateLift}$  (derived from Theorem~\ref{thm:bivariate})}

\begin{algproc}{$(U,V):=\mathsf{BivariateLift}
(M,D,P,Q,G,H,U_G,V_G;g,b)$}

\textbf{Input:}
$M=GH\in R_0^{r\times r}$, $r\ge2$, with
$\det G=g$ and $\det H=b=h\varphi^t$,
where $g,h\in K[x_1]\setminus\{0\}$, $t\ge1$,
$\gcd(h,p)=1$, and $\langle g,b\rangle=R_0$.
Suppose that
\[
PMQ=D\quad\text{over }(R_0)_p,
\qquad U_GGV_G=D_G\quad\text{over }R_0,
\]
where $D=\operatorname{diag}(\sigma_1,\ldots,\sigma_r)$
and $D_G=\operatorname{diag}(\gamma_1,\ldots,\gamma_r)$
are the Smith forms of $M$ and $G$, respectively,
with $\det D=\det M$ and $\gamma_i\mid\sigma_i$
for $1\le i\le r$.

\textbf{Output:}
$U,V\in\mathrm{GL}_r(R_0)$ such that $UMV=D$.

\begin{procsteps}

\ProcStep{1}
Set
\[
D_H:=D_G^{-1}D,\qquad
(P_p,Q_p):=(P,Q),\qquad
(P_b,Q_b):=(U_G,H^{-1}V_GD_H).
\]
Normalize both pairs to have determinant one
by compensating diagonal unit scalings.

\ProcStep{2}
Compute $a,c\in R_0$ with $ag+cb=1$.
Reduce $(P_p,Q_p)$ modulo $b$ and
$(P_b,Q_b)$ modulo $g$.
Combine them by the Chinese remainder
algorithm to obtain
\[
\overline P,\overline Q
\in\mathrm{SL}_r(R_0/\langle gb\rangle).
\]
Omit the reduction modulo $g$ if $g$ is a unit.

\ProcStep{3}
Factor $\overline P$ and $\overline Q$
into elementary matrices using the
reductions described above.
Lift their coefficients to $R_0$ and
multiply the factors to obtain
$P_0,Q_0\in\mathrm{SL}_r(R_0)$.

\ProcStep{4}
Compute $C=(P_0MQ_0-D)/d$ and set
\[
Z:=I_r+\operatorname{diag}
\left(\frac d{\sigma_1},\ldots,
\frac d{\sigma_r}\right)C,
\]
where $D=\operatorname{diag}(\sigma_1,\ldots,\sigma_r)$
and $d=\det D$.
Return $(U,V):=(P_0,Q_0Z^{-1})$.

\end{procsteps}
\end{algproc}

The elementary factorizations in Step~3 of
Procedure $\mathsf{BivariateLift}$ are computed
by Chinese remainder decomposition,
Euclidean reduction over residue-field polynomial
rings, and elementary elimination modulo
nilpotent ideals, as described in the proofs
of Lemmas~\ref{lem:nilpotent} and~\ref{lem:treequotient}.

\section*{Declaration of generative AI and AI-assisted technologies in the manuscript preparation process}

During the preparation of this work the authors used ChatGPT (OpenAI) to assist with language editing and reviewing the algorithmic procedures in Appendix A,  and preparing the proof-strategy diagram in Figure~\ref{fig:proof}.  After using this tool, the authors verified and edited the content as needed and take full responsibility for the content of the published article.

\bibliographystyle{elsarticle-harv}
\bibliography{smith_references}
\end{document}